 \documentclass[final,5p,times,twocolumn,authoryear]{elsarticle}

\usepackage{amsmath}
\usepackage{amssymb}
\usepackage{array}
\usepackage{multirow}
\usepackage{lipsum}
\usepackage{tikz}
\usetikzlibrary[arrows]
\usetikzlibrary{calc,through,backgrounds,patterns,positioning,arrows} 
\usetikzlibrary{decorations.markings} 
\usepackage{pgfplots}
\pgfplotsset{compat=1.18}
\usepackage{eurosym} 
\usepackage{comment}
\usepackage[shortlabels]{enumitem}

\newcommand{\Reals}{{\mathbb R}}

\journal{The Journal of Good Papers}

\begin{document}

\begin{frontmatter}

\title{Optimisation of profit for growing-finishing pigs under environmental constraints}

\author[first]{Aureli Alabert}
\affiliation[first]{organization={Department of Mathematics, Univ Autonoma de Barcelona}
            }

\author[first]{Rosa Camps}
\author[first]{Mercè Farré}
\author[second]{Marta Fornós}
\affiliation[second]{organization={Department of Animal and Food Science, Univ Autonoma de Barcelona}
            }
\author[third]{Francesc González\fnref{currAddress}}
\affiliation[third]{organization={Department of Animal and Food Science, Univ Autonoma de Barcelona}
            }
\fntext[currAddress]{Current address: AB Neo, P.C. 22520, Fraga (Spain)}
\author[fourth]{Patrick Morel}            
\affiliation[fourth]{organization={Monogastric Research Centre, Massey University}
            }
\author[second]{J.Francisco Pérez}
\author[second]{David Solà}

\begin{abstract}
In this paper, we develop a methodology for optimising the final profit of
a pig fattening farm, while imposing penalizations and constraints on the
environmental impact incurred. The goal is to maximise the overall profit 
per pig per day in monetary units.
\end{abstract}


\end{frontmatter}

\tableofcontents

\section{Introduction}
\label{introduction}

In this paper, we develop a methodology for optimising the final profit of
a pig fattening farm, while imposing penalizations and constraints on the
environmental impact incurred. The goal is to maximise the overall profit 
per pig per day in monetary units.

Pork is the most widely consumed meat product in Europe. Global pork production 
has increased fourfold over the last 50 years and is expected to continue 
growing (\cite{Lassaletta2019}). Consumption of pig meat
is projected to increase 8\% worldwide from 2023 to 2033, reaching
131 million tones, with developing countries leading the rise
(\cite{OECD-FAO2024}).

However, the size of the sector and the geographical concentration of farms 
rises a debate about the environmental risks of pig production. Hence, 
the sector must face the challenge of sustainability: support a growing demand for food, 
while ensuring the requirements of future generations, 
and contributing to the European Green Deal (\cite{GreenDeal2019}, \cite{Fetting2020}) set out to make Europe a 
climate-neutral continent in 2050.

Environmental impact of pork production comes from two sources: 
feed production and manure. The main one is the first, at a global scale; 
but the second one has an important local impact and has to be taken 
into account as well. On the other hand, the companies want to maximise 
their profits. Therefore, one faces an optimisation problem 
with two competing objectives: maximising profits and minimising environmental impact.

In the quest of a healthy and profitable swine industry, with a contention on the environmental
impacts incurred, there are several elements to consider. The central one is understanding how 
a pig grows due to the nutrients supplied in its feed. 
Clearly, there is a dependence
on the genotype for specific growth curves and body composition, but 
it is convenient to have a general model. 
This translates in parametrised curves that fit data and model the weight
and body fat percentage of the growing pigs, with different parameters
for different genotypes.
Our proposal is a mechanistic growth model. A review of such models will be
given in Section \ref{ssec:mechModels}.

A second element is the set of available ingredients to compose the mixture 
served to the animals. Given an energy density in kcal per kg of feed and 
a proportion g per kcal of amino acids per energy unit, classical 
feed formulation is able to determine the optimal proportion of ingredients
to incur in the lowest possible cost. Linear Programming (LP) or Mixed-Integer Programming (MIP)
are tools that provide an exact and fast solution to this problem.
Minimum and maximum requirements for minerals or other contents of the
ingredients can be set up as constraints, as well as conditions to the LP, and also other
constraints like a minimum of diversification of ingredients, 
or a maximum of certain ingredients. All this can be encompassed 
inside the LP or MIP formulation.
 
At the same time, ingredients yield a certain environmental impact, due to 
its production and transport and, indirectly, through manure (CO$_2$, CH$_4$
and NO$_2$) and enteric fermentation (CH$_4$). 
These impacts can be
partially integrated in the linear programming formulation, but not
completely. We consider several items of the Life Cycle Analysis methodology.

Finally, a price schedule at the slaughterhouses determine the income 
received for the meat. Subtracting the cost of the feed and of the weaner pig
from this income determines the final profit, in units of money per unit of time 
and place occupied (e.g. \euro\ per day per place). We will not consider other
possible costs. The turnover days should be nevertheless included.

The decision variables in this setting are the energy and amino acids to supply,
in each of one or several phases or periods (typically 2 to 4 in commercial 
conditions), and the end days of each period, including the final shipping day.
We will call a \emph{feeding strategy} the set of these variables. 
Finding the decision variables that yield optimal profit has mathematical and
computational difficulties. The problem is highly nonlinear and there is no
way to ensure that a global optimum has been found. 

\begin{figure*}[ht]
\centering
\includegraphics[scale=0.7]{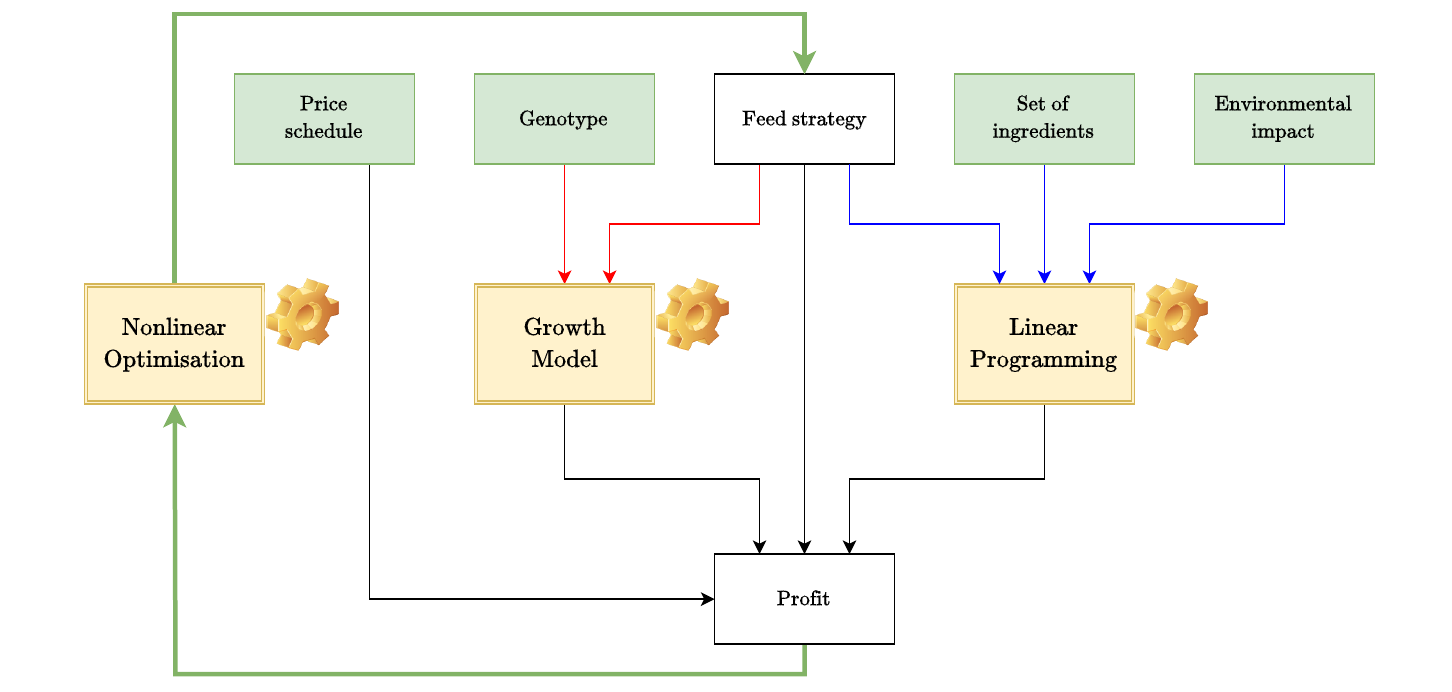}
\caption{Summary of the main elements: A nonlinear optimisation algorithm iterates over 
an objective profit function of the feed strategy. The function is defined through
a growth model and a linear formulation problem. Prices, genotypes, ingredients 
and impacts are fixed (configurable) parameters.}
\label{fig:computing}
\end{figure*}

A graphical summary of 
these elements and their interaction is pictured in Figure \ref{fig:computing}:
Given a feeding strategy, the growth model predicts the evolution of a typical
pig in terms of body weight and composition, while the LP produces a minimum
cost diet with the ingredients at hand. The price schedule and the cost of
the diet (together with the cost of the weaner pig) determines a profit.
A nonlinear optimisation algorithm must then be used to interactively
improve the feeding strategies towards more profitable ones. A stop 
condition (little progress or a maximum number of iterations) must be in place 
to halt the computations. 

The way the environmental impacts intervenes is more complex than what
looks like in the figure, and will be presented in detail later.

A crucial point is that the optimal strategy for a ``typical pig'' is 
never the best strategy for a herd. It is important to somehow introduce a
stochastic element in the optimisation. This will be discussed in Section
\ref{ssec:randomness}.

\bigskip

The present work have been inspired mainly by
\cite{MorelHill2013},
\cite{Mackenzie2016}, and 
\cite{Garcia-Launay2018}, papers that in some way or another
deal with the optimisation of profit
or other quantities, with regard to environmental impacts.
We comment them briefly in Sections \ref{ssec:earlyWorks} and \ref{ssec:LCA}

Experiments have been carried out 
under ideal commercial farm conditions and 
using specific feed strategies (energy densities and lysine-to-energy ratios)
for several genotypes and sexes.
These experiments have been used to estimate the parameters
of the function in our growth model.
They are explained in Section \ref{sec:results},
together with the optimisation results obtained.

\section{The Growth Model}\label{sec:growthModel}

\subsection{Mechanistic models}\label{ssec:mechModels}

We propose a \emph{mechanistic growth model}, that is, a model based on the
theoretical biological principles governing the transformation of energy and
amino acids in the feed into the daily deposition of protein, lipids, water,
and ash, aiming to reflect the underlying causal mechanisms.

In the terminology of \cite{Black-deLange1995}, this is a semi-mechanistic
model, since we do not descend to the level of biochemical reactions as in \cite{Halas2004}. 
There is
also an empirical component, which characterises particular genotypes and
sexes as parameters in the curves of body weight, feed intake, and body
protein. 
\bigskip

The literature on mechanistic growth models in swine can be traced back at
least to \cite{WhittemoreFawcett1974}. The basic components of such models
are described, for instance, in the review paper \cite{Moughan-Verstegen1988}:
body composition at the start of the growing stage (in terms of protein,
lipid, ash, and water); energy and amino acid intake; partitioning of energy
and utilisation of amino acids; and the upper limit to daily protein
retention. The output of the model should provide the day-by-day body
composition, together with commercially relevant quantities such as liveweight
gain, lean meat percentage, or carcass yield (\cite{deLange1995}).

Specific (semi-)mechanistic models, such as those proposed or used in
\cite{deLange1995}, \cite{vanMilgen2008}, \cite{HauschildPomarLovatto2010},
and \cite{Remus2020}, are based on curves describing body weight (BW), feed
intake (FI), and protein deposition (PD) throughout the animal's lifetime. We
follow the same general approach, but with different curve families.

The aim in \cite{Remus2020} was directed towards real-time precision feeding,
whereas our focus is on long-term prediction. Precision Livestock Farming
(PLF) aims to provide customised nutrition to
individual animals, rather than at the group level. This approach requires
monitoring equipment and software to acquire precise daily data on weight,
health, intake, etc., which is still not widely available in commercial farms.
See also \cite{HauschildLovattoPomar2012}, \cite{Andretta2018},
\cite{Pomar2019}, \cite{Tedeschi2021}, \cite{Jacobs-Remus2022}.

However, our growth model is independent of the age of the pigs. This allows
predictions to be updated (i.e., the simulation restarted) at any practical
moment when current data can be gathered; thus, feeding strategies can be
modified on the fly. Nevertheless, while individual data collection is
technically possible nowadays, it remains uncommon in production farms, and
the estimation of lean or protein and fat is infeasible or too invasive for
the animals.

Mechanistic models have their drawbacks, as pointed out by \cite{Dumas2008},
\cite{Tedeschi2019}, and \cite{EllisJacobs2020}, especially due to their slow
development as new biological facts are incorporated and experimental designs
are executed. In contrast to data-driven models (i.e., machine learning),
mechanistic models have the advantage of being explanatory and providing new
knowledge. A summary classification of mechanistic and data-driven models can
be found in \cite{EllisJacobs2020}.
\bigskip
\hrule
\bigskip

The goal of our model is to estimate the day-by-day evolution of pig weight and
body composition based solely on the net energy density $d$ of the feed (kcal/kg)
and the ratio $r$ of lysine to energy (g/kcal), starting from an initial weight
and body composition.
We assume that all other nutrient requirements (other essential amino acids
and minerals) are adequately met for development. This will be enforced by 
constraints in the formulation of the diets. 

It is also assumed that the pig's body consists of protein, lipids, water, and ash.
We do not descend to specific anatomical structures.

The values of $d$ and $r$ need not be constant throughout the entire growth
time span. They can take different values in different periods (usually from 2 to
4–5 in commercial farming). These values, and the time span when they are
applied, can be chosen, provided that suitable ingredients are available. Hence 
we view them as decision variables to optimise a measure of interest. This is what we do
in Section \ref{sec:optimisation}.

A model should, if possible, be re-startable at any time from
current data, with no dependence on the past. That means it is preferable to
make everything depend on the current weight, and not on the age of the animals.
Our model here satisfies this requirement. When the machinery is ready,
corrections to the predicted quantities can be made ``in real time'' (towards
PLF again).

\bigskip

\subsection{Growth curve and maximum protein deposition}

The growth model is guided by three references curves, with parameters adjusted from
experimental observations and depending on genotype and sex,
corresponding to the body weight as a function of time, 
the feed intake as a function of weight, and the body protein
content, also a function of weight.

Our model differs from that of \cite{vanMilgen2008} and the
related software INRAPorc, although it is based on the same (semi-)mechanistic
principles. 
They compute the daily protein deposition by defining first the marginal protein deposition
when feeding ad libitum, as a linearly decreasing function of body weight (up to some bound),
resulting in a curvilinear-plateau function of the energy intake (measured in multiples
of the maintenance energy), which depends on body weight
\cite[sec 2.3 and A3]{vanMilgen2008}. Our approach uses instead
a linear function of the energy up to 
a value $\mathrm{PD_{max}}(w)$ or up to lysine exhaustion, according to  
(\ref{eq:PD}) below.

We do take from \cite{vanMilgen2008} their expression relating body weight 
and empty body weight (\ref{eq:BWnew}), and the computation of the lean percentage
(\ref{eq:Lean}).  
For the empty body weight, that paper employs a linear-allometric function
of body protein and body lipid, whereas we use a linear
function of body protein, body lipid, ashes and water, as in \cite{deLange1995}.

\bigskip

\begin{figure}
\centering
    \begin{tikzpicture}[scale=1.5,
    thick,
    >=stealth',
    ]
    \colorlet{col1}{blue!40}
           \pgfmathsetmacro{\smax}{1.6}    
           \pgfmathsetmacro{\A}{2}
           \pgfmathsetmacro{\D}{0.4}
           \pgfmathsetmacro{\B}{\D^(-\smax)}
           \pgfmathsetmacro{\W}{\A*exp(-1)}
           \pgfmathsetmacro{\DG}{-\A*exp(-1)*ln(\D)}
                     
    \coordinate (O) at (0,0);
    \draw[->] (-0.2,0) -- (4.2,0) coordinate[label = {below:age}];
    \draw[->] (0,-0.2) -- (0,2.2) coordinate[label = {left:weight}];
    \draw[-, dashed, thin] (0,2) -- (4.2,2);
    \draw[red] plot[domain= 0:3.9 , variable=\x] (\x, {(\A)*exp(-(\B)*(\D)^\x)}); 
    \draw[red, dashed] plot[domain= 3.9:4.3 , variable=\x] (\x, {(\A)*exp(-(\B)*(\D)^\x)}); 
    \draw[-, dashed, thin] (\smax,0) -- (\smax, \W);
    \draw[-, ] plot[domain=\smax:3, variable=\x] (\x, {(\DG) *(\x- (\smax)) + (\W)});
    \node at (4.3, 2) {\small $A$};
    \node at (2.5, \W+.9) {\small $\mathrm{DG_{max}}$};
    \node at (3.7, \W+.8) {\small $\mathrm{BW}(s)$};
    \node at (\smax, -0.15) {\small $s_{\mathrm{max}}$};
    \end{tikzpicture}
\caption{The Gompertz function for growth, with asymptotic weight $A$ and maximum slope
$\mathrm{DG_{max}}$ at the inflection point $s_{\mathrm{max}}=-\log B/\log D$.}
\label{fig:Gompertz}    
\end{figure}
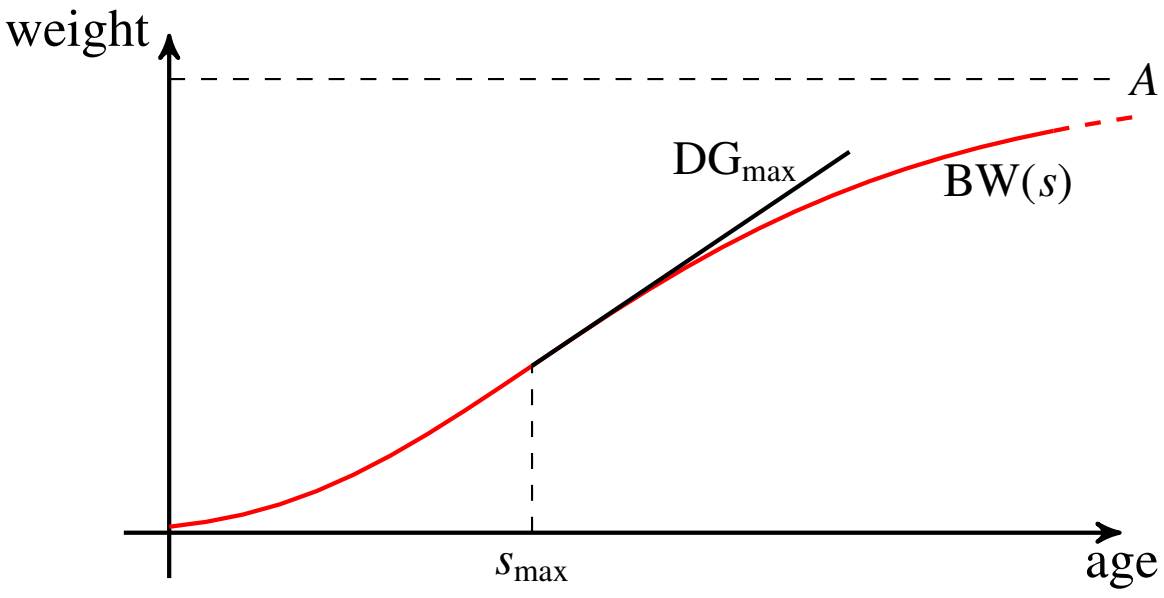

The classical Gompertz curve describes the relationship between
live body weight ($\mathrm{BW}$) and age $s$ (in days) as follows:
\begin{equation}\label{Gompertz}
\mathrm{BW}(s) = A\cdot \exp\{-B\cdot D^s\}
\end{equation}
where $A$ is the asymptotic adult weight, and $B>1$ and $0<D<1$ determine the
maximum daily gain ($\mathrm{DG}$):
\begin{equation*}
\mathrm{DG}_{\text{max}} = -e^{-1}\cdot A\cdot \log D 
\end{equation*}
and the day this maximum is reached:
\begin{equation*}
s_{\text{max}} = \frac{-\log B}{\log D}
\end{equation*}
(see Figure \ref{fig:Gompertz}).

For practical purposes, it is useful to express $\mathrm{BW}$ as a function of the time
elapsed $t$ since the day $s_0$ of arrival at the finishing farm, with initial
weight $\mathrm{BW}_0$. Thus, the precise age of the pig is not required: From
\begin{equation*}
\mathrm{BW}(t) = A\cdot \exp\{-B\cdot D^{s_0+t}\}
\end{equation*}
using $\mathrm{BW_0 := BW}(s_0)$
we obtain
\begin{equation} \label{eq:BW(t)}
\mathrm{BW}(t) = A\cdot \exp\Big\{\log\Big(\frac{\mathrm{BW_0}}{A}\Big)\cdot D^t\Big\}
\end{equation}

For simplicity, we write $w$ instead of $\mathrm{BW}$ in the sequel.

Parameters $A$, $B$, and $D$ are fitted using experimental data
for each particular genotype/sex. We do not use the Gompertz curve
to track the actual growth, but only to find the maximum daily protein 
deposition, $\mathrm{PD_{max}}$, of the given genotype/sex,
as follows. 

Body protein content ($\mathrm{BP}$) as a function of liveweight is
typically modelled as a quadratic curve 
\begin{equation}\label{eq:BP(w)}
\mathrm{BP}(w) = a_{bp}w^2 + b_{bp}w + c_{bp} 
\end{equation}
The daily protein deposition $\mathrm{PD}$ can be estimated as the derivative of
body protein $\mathrm{BP}$ with respect to time. Combining (\ref{eq:BP(w)}) and
(\ref{eq:BW(t)}), we obtain by the chain rule
\begin{equation}\label{eq:PD(t)}
\mathrm{PD}(t) = \log(w(t)/A)\cdot\log D \cdot w(t)\cdot \big(b_{bp}+2a_{bp}\cdot w(t)\big)
\end{equation}
Note that the daily deposition depends on $t$ only through the current weight $w(t)$.

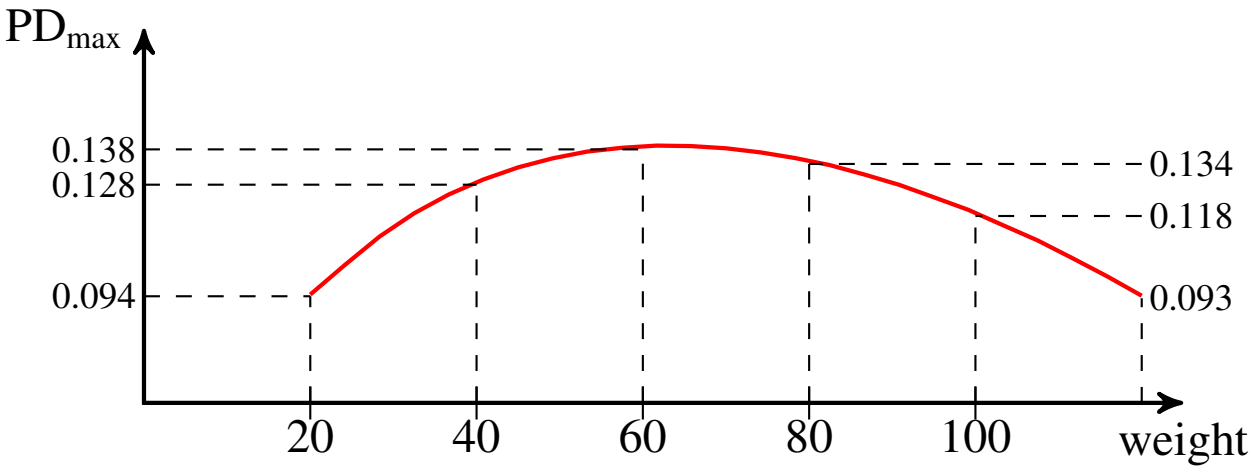
\begin{figure}[t]
\centering
    \begin{tikzpicture}[scale=0.055,
    thick,
    >=stealth',
    ]
    \colorlet{col1}{blue!40}
        \pgfmathsetmacro{\Afu}{170.1681}  
        \pgfmathsetmacro{\Bfu}{5.232978} 
        \pgfmathsetmacro{\Dfu}{ 0.9867331} 
        \pgfmathsetmacro{\Amu}{193.3305}  
        \pgfmathsetmacro{\Bmu}{5.282329}   
        \pgfmathsetmacro{\Dmu}{0.9874617}	 
        \pgfmathsetmacro{\Afq}{174.761}  
        \pgfmathsetmacro{\Bfq}{5.19884}  
        \pgfmathsetmacro{\Dfq}{0.9857246}
        \pgfmathsetmacro{\Amq}{199.9187}   
        \pgfmathsetmacro{\Bmq}{5.282329}    
        \pgfmathsetmacro{\Dmq}{0.9868476}

        \pgfmathsetmacro{\apdfu}{0.000012459}  
        \pgfmathsetmacro{\bpdfu}{0.1639567}
        \pgfmathsetmacro{\apdmu}{0.0000221414} 
        \pgfmathsetmacro{\bpdmu}{0.165641208}
        \pgfmathsetmacro{\apdfq}{-0.00000882417}        
        \pgfmathsetmacro{\bpdfq}{0.169059575}        
        \pgfmathsetmacro{\apdmq}{0.0000663988}    
        \pgfmathsetmacro{\bpdmq}{0.1635862}    

        \pgfmathsetmacro{\A}{\Afu} 
        \pgfmathsetmacro{\D}{\Dfu} 
        \pgfmathsetmacro{\a}{\apdfu} 
        \pgfmathsetmacro{\b}{\bpdfu}
                               
    \coordinate (O) at (0,0);
    \draw[->] (-0.2,0) -- (125,0) coordinate[label = {below:{\small weight}}];
    \draw[->] (0,-0.2) -- (0,45) coordinate[label = {left: {\small $\mathrm{PD_{max}}$}}];
    \draw[red] plot[domain= 20:120, variable=\x] (\x, {400*(ln(\x/(\Afu))*ln((\Dfu))*\x*((\bpdfu)+2*(\apdfu)*\x)-0.062)}); 
    
    \draw[-, thin] (20,-2) -- (20,2);
    \draw[-, thin] (40,-2) -- (40,2);
    \draw[-, thin] (60,-2) -- (60,2);
    \draw[-, thin] (80,-2) -- (80,2);
    \draw[-, thin] (100,-2) -- (100,2);
    \node at (20,-4) {\small $20$};
    \node at (40,-4) {\small $40$};
    \node at (60,-4) {\small $60$};
    \node at (80,-4) {\small $80$};
    \node at (100,-4) {\small $100$};
    
    \draw[-, thin, dashed] (0,12.82109 ) -- (20,12.82109);
    \draw[-, thin, dashed] (0, 26.23739) -- (40,26.23739);
    \draw[-, thin, dashed] (0, 30.4842) -- (60, 30.4842);
    \draw[-, thin, dashed] (120, 28.7307) -- (80,28.7307);
    \draw[-, thin, dashed] (120, 22.47209) -- (100,22.47209);
    
    \draw[-, thin, dashed] (20, 0)  -- (20,12.82109);
    \draw[-, thin, dashed] (40, 0) -- (40,26.23739);
    \draw[-, thin, dashed] (60, 0) -- (60, 30.4842);
    \draw[-, thin, dashed] (80, 0) -- (80,28.7307);
    \draw[-, thin, dashed] (100, 0) -- (100,22.47209);
    \draw[-, thin, dashed] (120, 0) -- (120,12.58336);
    
    \node at (-6, 12.82109) {\scriptsize $0.094$};
    \node at (-6, 26.23739) {\scriptsize $0.128$};
    \node at (-6, 30.4842) {\scriptsize $0.138$};
    \node at (126, 28.7307) {\scriptsize $0.134$};
    \node at (126,22.47209) {\scriptsize $0.118$};
    \node at (126,12.58336) {\scriptsize $0.093$};
        
    \end{tikzpicture}
\caption{$\mathrm{PD_{max}}$ as a function of weight; the units are kg in both axes.}
\label{fig:PDmax(w)}    
\end{figure}

For pigs fed ad libitum with high energy and amino acid content in optimal 
environment conditions, the function $\mathrm{PD}(w)$
must actually provide the maximum protein deposition, $\mathrm{PD_{max}}$, 
as a function of the present weight $w$. 
This function is concave in $w$, for all realistic parameters 
$A,D,a_{bp}, b_{bp}$ (see Figure \ref{fig:PDmax(w)}).
An extensive discussion on the determination 
$\mathrm{PD_{max}}$ and its importance in commercial production
can be read in \cite{deLangeMarty2001}.

\subsection{Feed intake and net energy}

The relation between 
ad libitum feed intake and the energy density supplied is a delicate point
\cite[sec 2.2]{vanMilgen2008}:
if ad libitum intake is related only to quantity depending on weight, 
a high-energy diet will lead to more energy intake. If intake is related only to net energy
supplied, a high-energy diet will result in decreased feed intake. 

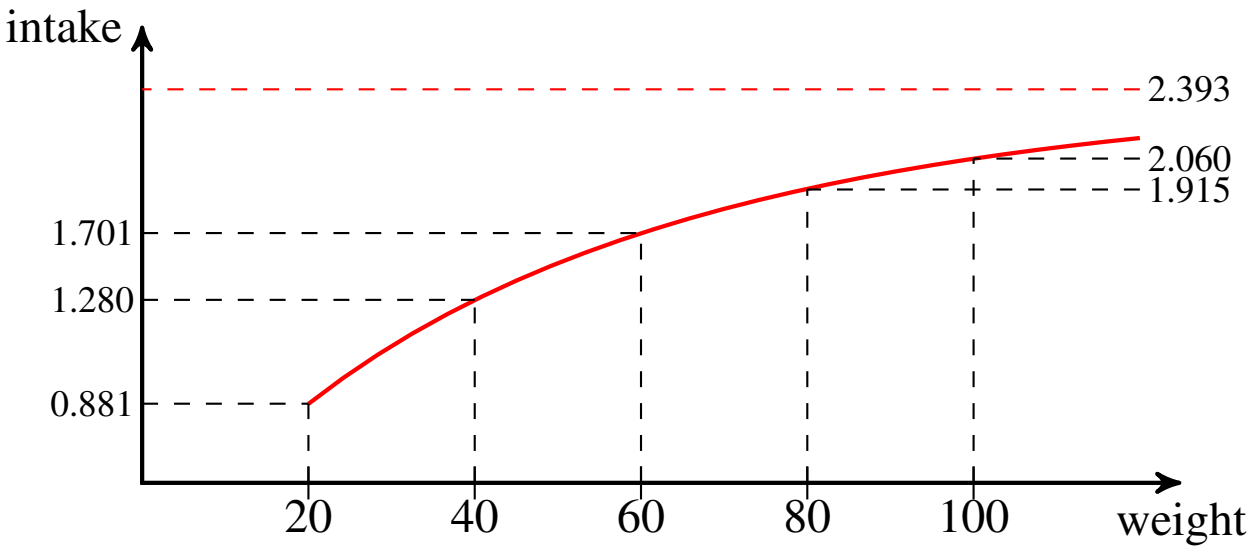
\begin{figure}[t]
\centering
    \begin{tikzpicture}[scale=0.055,
    thick,
    >=stealth',
    ]
    \colorlet{col1}{blue!40}
        \pgfmathsetmacro{\aFI}{2.392904}  
        \pgfmathsetmacro{\bFI}{-3.492515} 
        \pgfmathsetmacro{\cFI}{0.9058269} 

    \coordinate (O) at (0,0);
    \draw[->] (-0.2,0) -- (125,0) coordinate[label = {below:{\small weight}}];
    \draw[->] (0,-0.2) -- (0,55) coordinate[label = {left: {\small $\mathrm{intake}$}}];
    \draw[red] plot[domain= 20:120, variable=\x] (\x, {25*((\aFI)*(1-exp(-exp((\bFI))*\x^((\cFI))))-0.5)}); 
    
    \draw[-, thin] (20,-2) -- (20,2);
    \draw[-, thin] (40,-2) -- (40,2);
    \draw[-, thin] (60,-2) -- (60,2);
    \draw[-, thin] (80,-2) -- (80,2);
    \draw[-, thin] (100,-2) -- (100,2);
    \node at (20,-4) {\small $20$};
    \node at (40,-4) {\small $40$};
    \node at (60,-4) {\small $60$};
    \node at (80,-4) {\small $80$};
    \node at (100,-4) {\small $100$};
    
    \draw[-, thin, dashed] (0,9.516403) -- (20,9.516403);
    \draw[-, thin, dashed] (0, 22.00346) -- (40, 22.00346);
    \draw[-, thin, dashed] (0,30.03537) -- (60, 30.03537);
    \draw[-, thin, dashed] (120, 35.27651) -- (80, 35.27651);
    \draw[-, thin, dashed] (120, 38.99535) -- (100,38.99535);
    \draw[-, thin, dashed, red] (120,  47.3226) -- (0, 47.3226);

    \draw[-, thin, dashed] (20, 0)  -- (20,9.516403);
    \draw[-, thin, dashed] (40, 0) -- (40,22.00346);
    \draw[-, thin, dashed] (60, 0) -- (60,30.03537);
    \draw[-, thin, dashed] (80, 0) -- (80, 35.27651);
    \draw[-, thin, dashed] (100, 0) -- (100,38.99535);
    
    \node at (-6, 9.516403) {\scriptsize $0.881$};
    \node at (-6, 22.00346) {\scriptsize $1.280$};
    \node at (-6, 30.03537) {\scriptsize $1.701$};
    \node at (126, 35.27651) {\scriptsize $1.915$};
    \node at (126, 38.99535) {\scriptsize $2.060$};
    \node at (126, 47.3226) {\scriptsize $2.393$};
        
      \end{tikzpicture}
\caption{Feed intake in kg as a function of weight. The parameter $a_\mathrm{FI}$ is the 
asymptotic value.}
\label{fig:FI(w)}    
\end{figure}

Feed intake ($\mathrm{FI}$) is considered, as usual, as a function of
liveweight (\cite{Bridges1986})
\begin{equation*}
\mathrm{FI}(w) = a_{FI}\cdot\big(1-\exp\big\{-\exp\{b_{FI}\}\cdot w^{c_{FI}}\big\}\big)
\end{equation*}
for some parameters $a_{FI}$, $b_{FI}$, $c_{FI}$ (Figure \ref{fig:FI(w)}).
These parameters have to be estimated by means of nonlinear least-squares
optimisation for each genotype. 
But we must introduce somehow a dependency on the energy density $d$. 

To this end, a growth performance database of 
growing–finishing [Pietrain x (Large-White x Landrade)] pigs reared 
under intensive, thermoneutral conditions, was analyzed. The animals were fed two 
experimental diets differing in net energy content: 2350 kcal/kg vs. 2550 kcal/kg, 
and by a single-period feeding program. The experiment included a total of 24 pens per diet, 
comprising 12 pens of intact males and 12 pens of females. At the start of the trial, 
pigs had an average BW of 15.0 kg, reaching 109.3 kg BW at the end of the 
125-day experimental period. Pen feed intake was recorded weekly, and individual 
pigs’ BW was measured on days 0, 9, 23, 35, 77, and 125.

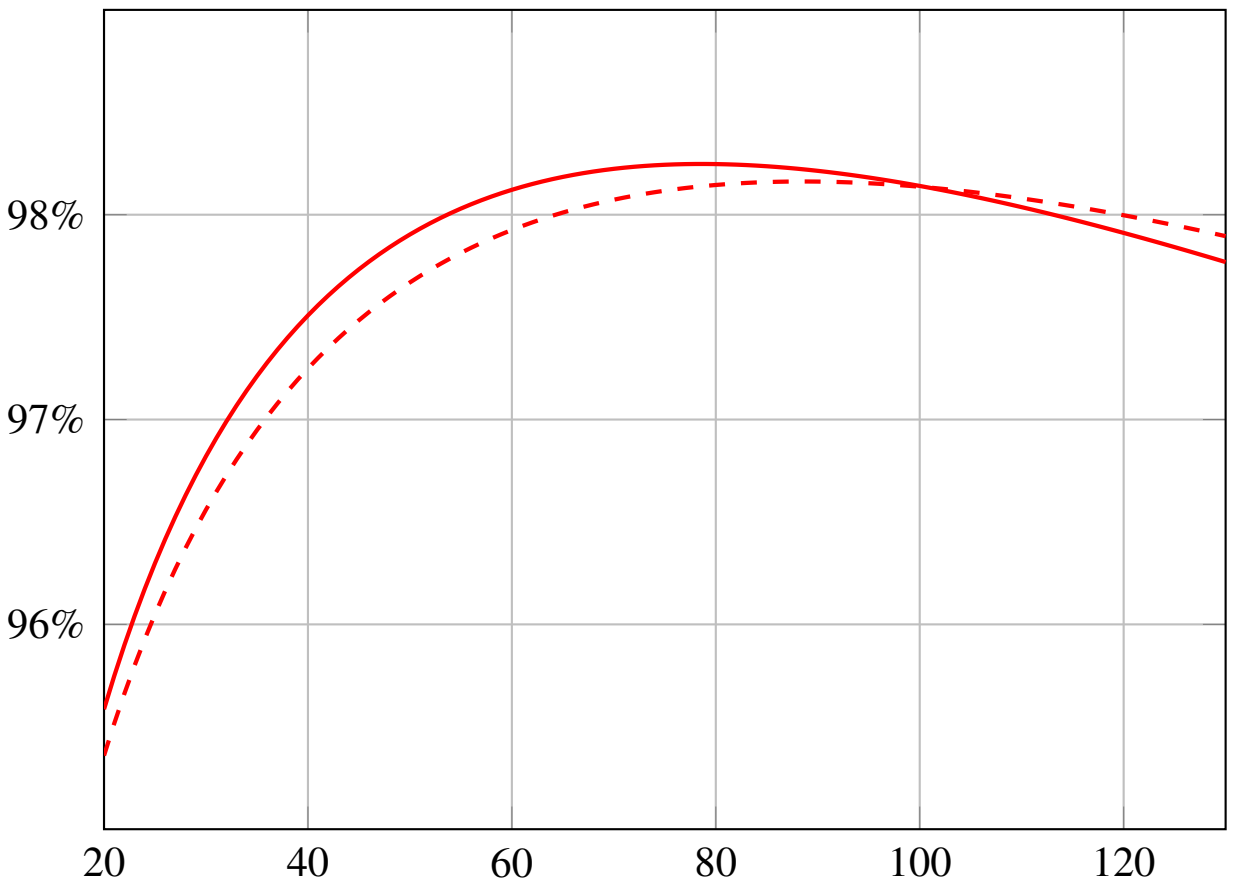
\begin{figure}
\begin{tikzpicture}
\begin{axis}[
    grid=major,
    legend pos=north west,
    width=9cm, 
    height=7cm, 
    tick label style={font=\footnotesize}, 
    enlarge x limits=false,              
    ytick={0.96, 0.97, 0.98}, 
    yticklabels={96\%, 97\%, 98\%}, 
    ymin=0.95, 
    ymax=0.99,  
]

\addplot[
    color=red,
    thick
] table [x=bw, y=gw.f] {
  n    bw    gw.f    gw.m
  1    20 0.9558560 0.9535940
  2    21 0.9574768 0.9551587
  3    22 0.9589914 0.9566224
  4    23 0.9604092 0.9579943
  5    24 0.9617385 0.9592825
  6    25 0.9629864 0.9604941
  7    26 0.9641594 0.9616352
  8    27 0.9652632 0.9627116
  9    28 0.9663029 0.9637280
  10   29 0.9672831 0.9646888
  11   30 0.9682078 0.9655981
  12   31 0.9690808 0.9664593
  13   32 0.9699055 0.9672757
  14   33 0.9706850 0.9680502
  15   34 0.9714220 0.9687854
  16   35 0.9721191 0.9694838
  17   36 0.9727787 0.9701475
  18   37 0.9734029 0.9707785
  19   38 0.9739938 0.9713788
  20   39 0.9745531 0.9719500
  21   40 0.9750825 0.9724937
  22   41 0.9755838 0.9730114
  23   42 0.9760582 0.9735044
  24   43 0.9765071 0.9739740
  25   44 0.9769319 0.9744213
  26   45 0.9773338 0.9748474
  27   46 0.9777137 0.9752533
  28   47 0.9780728 0.9756400
  29   48 0.9784120 0.9760084
  30   49 0.9787322 0.9763592
  31   50 0.9790344 0.9766934
  32   51 0.9793192 0.9770115
  33   52 0.9795874 0.9773142
  34   53 0.9798399 0.9776023
  35   54 0.9800771 0.9778764
  36   55 0.9802998 0.9781369
  37   56 0.9805086 0.9783844
  38   57 0.9807040 0.9786195
  39   58 0.9808866 0.9788427
  40   59 0.9810569 0.9790543
  41   60 0.9812153 0.9792548
  42   61 0.9813623 0.9794447
  43   62 0.9814985 0.9796244
  44   63 0.9816241 0.9797941
  45   64 0.9817396 0.9799543
  46   65 0.9818453 0.9801052
  47   66 0.9819416 0.9802473
  48   67 0.9820289 0.9803808
  49   68 0.9821075 0.9805060
  50   69 0.9821777 0.9806232
  51   70 0.9822398 0.9807326
  52   71 0.9822940 0.9808346
  53   72 0.9823407 0.9809293
  54   73 0.9823801 0.9810169
  55   74 0.9824124 0.9810978
  56   75 0.9824380 0.9811721
  57   76 0.9824570 0.9812400
  58   77 0.9824696 0.9813017
  59   78 0.9824761 0.9813574
  60   79 0.9824767 0.9814073
  61   80 0.9824715 0.9814515
  62   81 0.9824607 0.9814903
  63   82 0.9824446 0.9815237
  64   83 0.9824233 0.9815520
  65   84 0.9823969 0.9815752
  66   85 0.9823657 0.9815936
  67   86 0.9823297 0.9816072
  68   87 0.9822892 0.9816162
  69   88 0.9822443 0.9816208
  70   89 0.9821950 0.9816210
  71   90 0.9821416 0.9816169
  72   91 0.9820841 0.9816087
  73   92 0.9820228 0.9815965
  74   93 0.9819577 0.9815804
  75   94 0.9818888 0.9815604
  76   95 0.9818165 0.9815368
  77   96 0.9817407 0.9815096
  78   97 0.9816615 0.9814788
  79   98 0.9815791 0.9814446
  80   99 0.9814935 0.9814070
  81  100 0.9814048 0.9813662
  82  101 0.9813132 0.9813222
  83  102 0.9812188 0.9812751
  84  103 0.9811215 0.9812250
  85  104 0.9810215 0.9811719
  86  105 0.9809189 0.9811160
  87  106 0.9808137 0.9810572
  88  107 0.9807060 0.9809957
  89  108 0.9805960 0.9809315
  90  109 0.9804836 0.9808648
  91  110 0.9803689 0.9807954
  92  111 0.9802521 0.9807236
  93  112 0.9801331 0.9806493
  94  113 0.9800120 0.9805726
  95  114 0.9798889 0.9804937
  96  115 0.9797638 0.9804124
  97  116 0.9796369 0.9803289
  98  117 0.9795081 0.9802433
  99  118 0.9793775 0.9801555
  100 119 0.9792452 0.9800657
  101 120 0.9791112 0.9799738
  102 121 0.9789755 0.9798800
  103 122 0.9788383 0.9797842
  104 123 0.9786995 0.9796865
  105 124 0.9785592 0.9795870
  106 125 0.9784175 0.9794856
  107 126 0.9782743 0.9793825
  108 127 0.9781298 0.9792776
  109 128 0.9779839 0.9791710
  110 129 0.9778368 0.9790628
  111 130 0.9776884 0.9789529
};

\addplot[
    color=red,
    thick,
    dashed
] table [x=bw, y=gw.m] {
  n  bw    gw.f    gw.m
  1    20 0.9558560 0.9535940
  2    21 0.9574768 0.9551587
  3    22 0.9589914 0.9566224
  4    23 0.9604092 0.9579943
  5    24 0.9617385 0.9592825
  6    25 0.9629864 0.9604941
  7    26 0.9641594 0.9616352
  8    27 0.9652632 0.9627116
  9    28 0.9663029 0.9637280
  10   29 0.9672831 0.9646888
  11   30 0.9682078 0.9655981
  12   31 0.9690808 0.9664593
  13   32 0.9699055 0.9672757
  14   33 0.9706850 0.9680502
  15   34 0.9714220 0.9687854
  16   35 0.9721191 0.9694838
  17   36 0.9727787 0.9701475
  18   37 0.9734029 0.9707785
  19   38 0.9739938 0.9713788
  20   39 0.9745531 0.9719500
  21   40 0.9750825 0.9724937
  22   41 0.9755838 0.9730114
  23   42 0.9760582 0.9735044
  24   43 0.9765071 0.9739740
  25   44 0.9769319 0.9744213
  26   45 0.9773338 0.9748474
  27   46 0.9777137 0.9752533
  28   47 0.9780728 0.9756400
  29   48 0.9784120 0.9760084
  30   49 0.9787322 0.9763592
  31   50 0.9790344 0.9766934
  32   51 0.9793192 0.9770115
  33   52 0.9795874 0.9773142
  34   53 0.9798399 0.9776023
  35   54 0.9800771 0.9778764
  36   55 0.9802998 0.9781369
  37   56 0.9805086 0.9783844
  38   57 0.9807040 0.9786195
  39   58 0.9808866 0.9788427
  40   59 0.9810569 0.9790543
  41   60 0.9812153 0.9792548
  42   61 0.9813623 0.9794447
  43   62 0.9814985 0.9796244
  44   63 0.9816241 0.9797941
  45   64 0.9817396 0.9799543
  46   65 0.9818453 0.9801052
  47   66 0.9819416 0.9802473
  48   67 0.9820289 0.9803808
  49   68 0.9821075 0.9805060
  50   69 0.9821777 0.9806232
  51   70 0.9822398 0.9807326
  52   71 0.9822940 0.9808346
  53   72 0.9823407 0.9809293
  54   73 0.9823801 0.9810169
  55   74 0.9824124 0.9810978
  56   75 0.9824380 0.9811721
  57   76 0.9824570 0.9812400
  58   77 0.9824696 0.9813017
  59   78 0.9824761 0.9813574
  60   79 0.9824767 0.9814073
  61   80 0.9824715 0.9814515
  62   81 0.9824607 0.9814903
  63   82 0.9824446 0.9815237
  64   83 0.9824233 0.9815520
  65   84 0.9823969 0.9815752
  66   85 0.9823657 0.9815936
  67   86 0.9823297 0.9816072
  68   87 0.9822892 0.9816162
  69   88 0.9822443 0.9816208
  70   89 0.9821950 0.9816210
  71   90 0.9821416 0.9816169
  72   91 0.9820841 0.9816087
  73   92 0.9820228 0.9815965
  74   93 0.9819577 0.9815804
  75   94 0.9818888 0.9815604
  76   95 0.9818165 0.9815368
  77   96 0.9817407 0.9815096
  78   97 0.9816615 0.9814788
  79   98 0.9815791 0.9814446
  80   99 0.9814935 0.9814070
  81  100 0.9814048 0.9813662
  82  101 0.9813132 0.9813222
  83  102 0.9812188 0.9812751
  84  103 0.9811215 0.9812250
  85  104 0.9810215 0.9811719
  86  105 0.9809189 0.9811160
  87  106 0.9808137 0.9810572
  88  107 0.9807060 0.9809957
  89  108 0.9805960 0.9809315
  90  109 0.9804836 0.9808648
  91  110 0.9803689 0.9807954
  92  111 0.9802521 0.9807236
  93  112 0.9801331 0.9806493
  94  113 0.9800120 0.9805726
  95  114 0.9798889 0.9804937
  96  115 0.9797638 0.9804124
  97  116 0.9796369 0.9803289
  98  117 0.9795081 0.9802433
  99  118 0.9793775 0.9801555
  100 119 0.9792452 0.9800657
  101 120 0.9791112 0.9799738
  102 121 0.9789755 0.9798800
  103 122 0.9788383 0.9797842
  104 123 0.9786995 0.9796865
  105 124 0.9785592 0.9795870
  106 125 0.9784175 0.9794856
  107 126 0.9782743 0.9793825
  108 127 0.9781298 0.9792776
  109 128 0.9779839 0.9791710
  110 129 0.9778368 0.9790628
  111 130 0.9776884 0.9789529
};

\end{axis}
\end{tikzpicture}
\caption{Percentage of feed intake observed when the energy density changes from $d_0=2350$ to 
$d_1=2550$ kcal/kg as a function of body weight. Solid line is for females and dashed line for males.}
\end{figure}

To gain some insight in the way pigs ``compensate'' a change in energy density with
a contrary change in intake, we have approximated from the real data a function 
$\mathrm{g}(w)$ (actually a table for integer weights) giving the observed proportion
of feed 
actually ingested at $d_1=2550$  
with respect to the intake at the base energy $d_0=2350$. 
The behaviour can be seen in Figure 5 and there are evident differences for
males and females. Compensation tends to decrease asymptotically with age (weight)
for males, whereas females increase their compensation again from some point 
onwards. 

With the computed proportion $\mathrm{g}(w)$ and the adjusted base Bridges curve $\mathrm{FI}(w,d_0)$,
a linear approximation to the variation of intake with respect to energy leads 
to the expression
\begin{equation}\label{FI(w,d)}
\mathrm{FI}(w,d)=\nu(w,d)\mathrm{FI}(w,d_0) 
\end{equation}
where 
\begin{equation*}
\nu(w,d)=1+ \frac{d-d_0}{d_1-d_0}\big(\mathrm{g}(w)-1\big)
\end{equation*}
As long as a new genotype can be assimilated to one for which $g(w)$
has already been estimated, the factor $\nu$ can transform a
base feed intake $\mathrm{FI}(w,d_0)$, for some density $d_0$ to 
the estimated feed intake at another density $d$.

\bigskip

\subsection{Simulation of daily growth}
In this subsection we describe the day-by-day simulation of the pig
growth. Figure \ref{fig:growthModGraph} features the flow of computations.

We start with some values of body weight $\mathrm{BW}$, body protein content $\mathrm{BP}$,
and body lipid content $\mathrm{BL}$. We discuss later the initialisation of these
quantities. 
From the present body weight, the maximum protein deposition $\mathrm{PD_{max}}$
is determined, using (\ref{eq:PD(t)}).
 
The ad libitum Feed Intake function $\mathrm{FI}_{al}$ (\ref{FI(w,d)})
corresponding to the current body weight and energy density provided
$d$, is computed by (\ref{FI(w,d)}), and from there the 
total net energy ingested under ideal ad libitum
conditions $\mathrm{NE}_{al} = d\cdot \mathrm{FI}_{al}$. These quantities may be
reduced by a factor $p \leq 1$ if conditions are not ideal, 
for example due to climatology (\cite{Andretta2021}).
We denote $\mathrm{FI} = p\cdot \mathrm{FI}_{al}$ and $\mathrm{NE} =
p\cdot \mathrm{NE}_{al}$ the final feed intake and net energy, in kg 
and kcal respectively. 
Let $r$ be the ratio of lysine to energy present in the feed, in g/kcal. The
standardised ileal digestible lysine ingested is therefore $\mathrm{SIDLys} = r\cdot
\mathrm{NE}$. Note that $d$, $r$ and $p$ can be different in different periods.

\bigskip

The energy and lysine required for maintenance are functions of body weight,
\begin{equation*}
\mathrm{NE_{m}}(w):= \mathrm{a_E} \cdot w^{\mathrm{b_E}}
\qquad
\mathrm{Lys_{m}}(w) := \mathrm{a_L}\cdot w^{\mathrm{b_L}}
\end{equation*}
(\cite{NRC2012}),
for some $\mathrm{a_E}$, $\mathrm{b_E}$, $\mathrm{a_L}$, and $\mathrm{b_L}$,
generally considered independent of sex and genotype. However, slightly greater
values of $\mathrm{a_E}$ can be observed for some particularly
active genotypes. 

The difference between the net energy ad libitum and the maintenance energy is
the energy available for growth; similarly for lysine, except for
a lysine retention efficiency factor, $\mathrm{efLys}$. We denote them by
$\mathrm{E}$ and $\mathrm{Lys}$, and for notational simplicity we usually omit
the dependence on $w$, $d$, and $r$:
\begin{align*}
\mathrm{E}&:= \mathrm{NE_{al}}(w,d) - \mathrm{NE_{m}}(w)
\\
\mathrm{Lys}&:= \big(\mathrm{SIDLys}(w,r) - \mathrm{Lys_{m}}(w)\big)\cdot \mathrm{efLys}
\end{align*}
$\mathrm{efLys}$ can be between 0.70 and 0.75. We take 0.72 (\cite{vanMilgen2015}).

The net energy $\mathrm{E}$ is partitioned into protein and lipid deposition.
This partitioning is conditioned by the minimum lipid to protein ratio,
commonly denoted $\mathrm{minLP}$, a quantity that depends strongly on the genotype.
Let $k_1$ and $k_2$ be the kilocalories of net energy required for the
deposition of 1~kg of protein and 1~kg of lipid, respectively. The total energy
needed to deposit 1~kg of protein is therefore $k_1+k_2\cdot \mathrm{minLP}$. 
Let LysToProt be
the amount of lysine needed for the deposition of the same amount of protein. 
Recalling that (\ref{eq:PD(t)}) is interpreted as the maximum possible daily
protein deposition $\mathrm{PD_{max}}$ for a given weight,  
we have that the effective protein deposition in kg on a given day is the smallest of three
quantities:
\begin{equation}\label{eq:PD}
\mathrm{PD} = \min\Big\{\mathrm{PD_{max}},\ \frac{\mathrm{Lys}}{\mathrm{LysToProt}},\
\frac{\mathrm{E}}{k_1+k_2\cdot\mathrm{minLP}} \Big\}
\end{equation}
In other words, as a linearly increasing function of $E$, the third expression in (\ref{eq:PD})
gives the protein deposition, until $\mathrm{PD_{max}}$
or until lysine exhaustion. 
Constants $k_1$, $k_2$, and $\mathrm{LysToProt}$ do not depend on genotype or
sex (\cite{vanMilgenQuiniouNoblet2000}, \cite{vanMilgen2015}). 

Once the protein deposition has been computed, we can deduce from (\ref{eq:PD}) 
the net energy really used for protein deposition, $\mathrm{E_{PD}}$. The remaining energy is
assigned to lipid deposition, $\mathrm{E_{LD}}$, from which the lipid
deposition itself $\mathrm{LD}$ can be determined:
\begin{equation*}
\mathrm{E_{PD}} = \mathrm{PD}\cdot k_1\qquad
\mathrm{E_{LD}} = \mathrm{E} - \mathrm{E_{PD}}\qquad
\mathrm{LD} = \frac{\mathrm{E_{LD}}}{k_2}
\end{equation*}

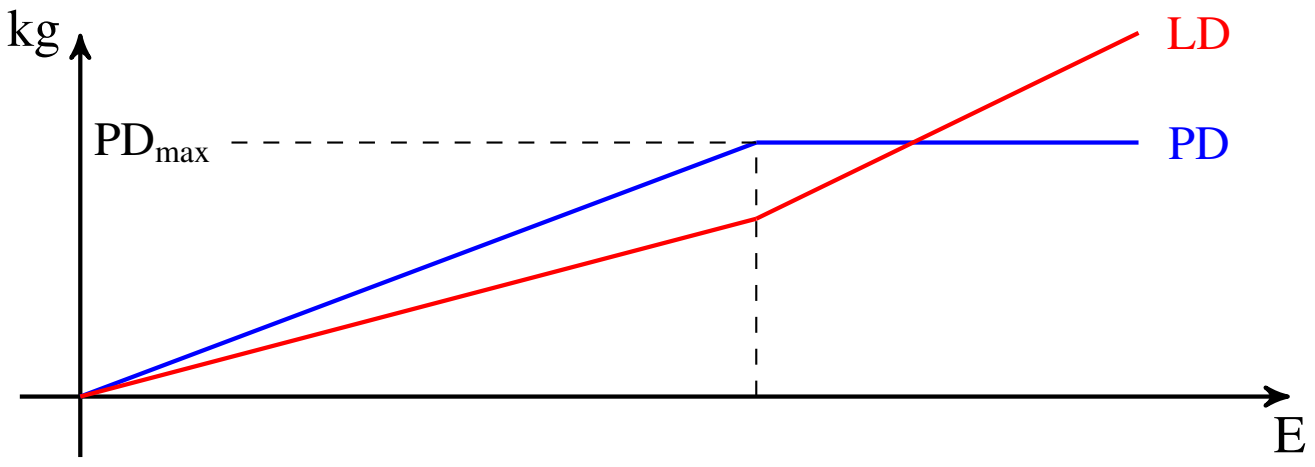
\begin{figure}[t]
       \begin{tikzpicture}[scale=2,
       thick,
       >=stealth',
       ]    
       \pgfmathsetmacro{\kone}{5.7}
       \pgfmathsetmacro{\ktwo}{9.6}
       \pgfmathsetmacro{\minLP}{0.70}
       \pgfmathsetmacro{\PDmax}{0.12} 
       \pgfmathsetmacro{\hScale}{1.5}
       \pgfmathsetmacro{\vScale}{7}
       \pgfmathsetmacro{\div}{\hScale*(\kone + \ktwo * \minLP) * \PDmax}
       \pgfmathsetmacro{\LDposition}{\vScale*(3.5/\hScale-\PDmax*\kone)/\ktwo}

       \colorlet{col1}{blue!40};
       \coordinate (O) at (0,0);
       \coordinate (M) at (\div , -0.1);
       \draw[->] (-0.2,0) -- (4,0) coordinate[label = {below:E}];
       \draw[->] (0,-0.2) -- (0,1.2) coordinate[label = {left:kg}];
       
       \draw[-, blue] plot[domain=0:\div, variable=\x] (\x, {(\vScale)*\x/(\hScale)/((\kone)+(\ktwo)*(\minLP))});
       \draw[-, blue] plot[domain=\div:3.5, variable=\x] (\x, {(\vScale)*(\PDmax)});
       \draw[-, red] plot[domain=0:\div, variable=\x] (\x, {(\vScale)*\x/(\hScale)/((\kone)+(\ktwo)*(\minLP))*(\minLP)});
       \draw[-, red] plot[domain=\div:3.5, variable=\x] (\x, {(\vScale)*(\x/(\hScale)-(\PDmax)*(\kone))/(\ktwo)});

       \node at (3.7, \vScale*\PDmax) {\small\color{blue} PD};
       \node at (3.7, \LDposition) {\small\color{red} LD};
       \draw[-, thin, dashed] (\div, 0) -- (\div, \vScale*\PDmax);
       \draw[-, thin, dashed] (0+0.5, \vScale*\PDmax) node[left] {\small $\mathrm{PD_{max}}$} -- (\div, \vScale*\PDmax);

       \end{tikzpicture}
\caption{Deposition of protein and lipid as a function of the energy, for a fixed 
body weight. The excess energy when $\mathrm{PD_{max}}$ is attained is devoted to  
lipid deposition only. Lysine is assumed non-limiting here.}
\label{fig:PDandLD}       
\end{figure}

\begin{figure*}[ht]
\centering
\includegraphics[scale=1]{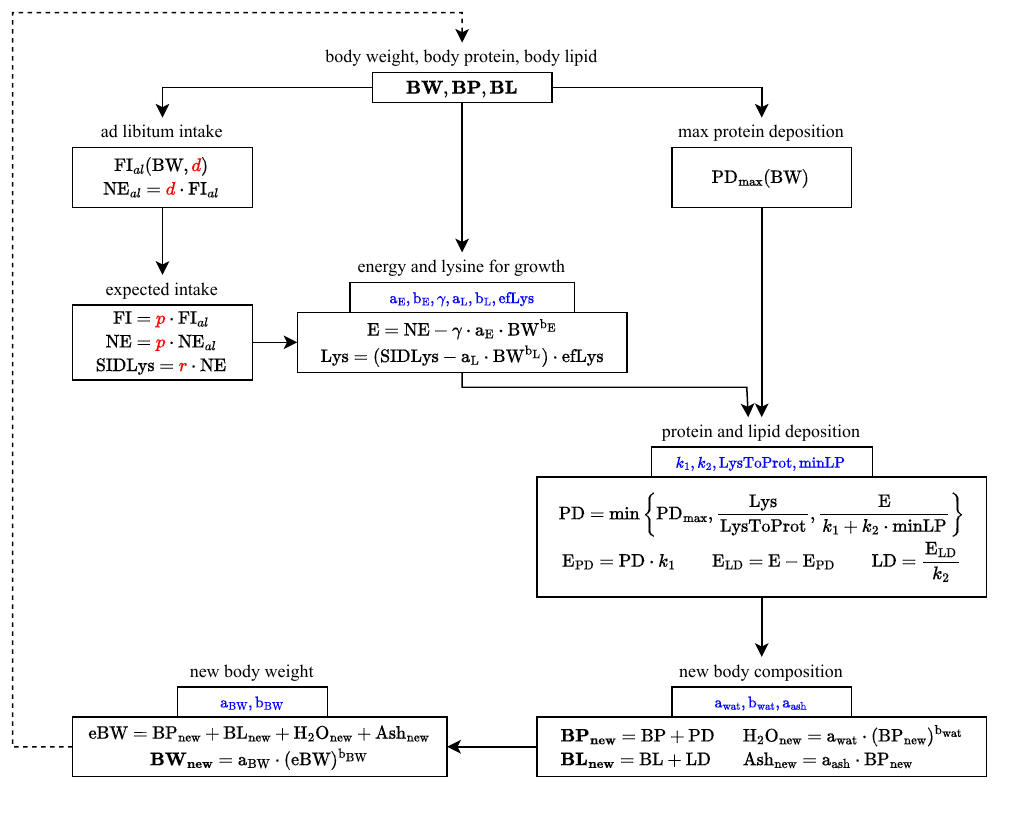}
\caption{Flow of computations in the growth model: Change in body weight \textbf{BW}, 
body protein \textbf{BP} and body lipid \textbf{BL} in one given day. 
}
\label{fig:growthModGraph}
\end{figure*}

In contrast with \cite{vanMilgen2008} or \cite{vanMilgenQuiniouNoblet2000}, who
propose Gompertz curves, we use simple piecewise linear functions for protein
and lipid depositions, see Figure \ref{fig:PDandLD} (\cite{Quiniou1995},
\cite{Black-deLange1995}, \cite{vanMilgenNoblet1999}).

Protein and lipid daily deposition $\mathrm{PD}$ and $\mathrm{LD}$ are added to  
the current body protein and lipid contents, $\mathrm{BP}$ and $\mathrm{BL}$,  
to obtain the updated body protein and lipid content:  
\begin{equation*}
\mathrm{BP_{new} = BP + PD \qquad BL_{new} = BL + LD}
\end{equation*}
To calculate the empty body weight, the water and ash content corresponding to  
the new protein and lipid content must be added:  
\begin{equation}\label{eq:H2OAsh}
\mathrm{H_2O_{new} = a_{wat}\cdot (BP_{new})^{b_{wat}} \qquad 
Ash_{new} = a_{ash}\cdot BP_{new} }
\end{equation}
The standard allometric expression of the first function is taken from
\cite{deLangeMorelBirkett2003}, but the parameters in our study have
been adjusted using computer tomography measures. 
In the second we use the constant $\mathrm{a_{ash}=0.189}$ from  
\cite{Noblet1994}. 
Constant $\mathrm{a_{ash}}$ is considered independent of 
genotype and sex, $\mathrm{a_{wat}}$, $\mathrm{b_{wat}}$
have slight variations among the genotypes studied.   
The content of water is the largest part
of the body composition, hence it is determinant
for the remaining proportions.

The empty  
and full body weights are then given by  
\begin{equation}\label{eq:BWnew}
\begin{split}
\mathrm{eBW_{new}} &= \mathrm{BP_{new} + BL_{new} +  H_2O_{new} + Ash_{new} }\\ 
\mathrm{BW_{new}} &=  \mathrm{a_{BW}\cdot (eBW_{new})^{b_{BW}}} 
\end{split}
\end{equation}
We take $\mathrm{a_{BW}}=1.1217$, $\mathrm{b_{BW}}=0.9860$ following 
\cite{vanMilgen2008}, being a simpler alternative  
$\mathrm{a_{bw}}=1/0.95$, $\mathrm{b_{bw}}=1$ as in 
\cite{deLange1995}.
The first option more accurately reflects the fact that for young pigs 
the gut fill is a significantly greater proportion of live body weight than for
mature pigs (\cite{deLangeMorelBirkett2003}).
This completes the loop.

\bigskip

Concerning the initialisation values, if the starting initial body protein 
and lipid are assumed known, then ashes 
and water are deduced from body protein as in (\ref{eq:H2OAsh}), 
and the initial body weight can be computed as in 
(\ref{eq:BWnew}).
These are the assumptions of \cite{deLange1995}, where in addition 
body lipid is assumed to be equal to 
$\mathrm{minLP\cdot BP}$.
 
If only the initial body weight is known, which is possibly a more realistic
assumption, then formula (\ref{eq:BP(w)}) 
can be applied as an initial approximation for body protein. Body lipid is 
then derived assuming equalities 
(\ref{eq:H2OAsh})-(\ref{eq:BWnew}) at the starting time, 
provided $\mathrm{BL\ge minLP\cdot BP}$. 
Should this inequality not hold, the assumed body protein must be lowered
until it is satisfied.

\bigskip

For the lean meat percentage, we use in all cases the formula in \cite{vanMilgen2008}
\begin{equation}\label{eq:Lean}
\mathrm{Lean\% = 72.58 -43.49\cdot \frac{BL}{eBW}}
\end{equation}
In practice a calibration could be necessary, depending on the method
used at the slaughterhouse to determine the lean percentage (e.g. backfat thickness).

Since growth is computed on a daily basis, the values of energy density $d$ 
and lysine proportion $r$  
need not remain constant throughout the entire growth time span. In  
practice, several periods with different feeding strategies are typically  
implemented. 
The growth with multiperiod strategies is simulated changing the values of
$d$ and $r$ at the day of period change. 

In Section \ref{sec:results}, we list the specific values
of all parameters that are used or estimated for the genotypes
studied.

\subsection{Randomness}\label{ssec:randomness}

Randomness plays an essential role in mathematical models in general,
as all real phenomena are subject to uncertainties that deterministic 
models cannot capture.

With the growth model above we predict the behaviour of an average animal, the one 
that behaves exactly as the adjusted parameters dictate;
however, due to the nonlinear and discontinuous nature of the 
revenue 
(see Subsection \ref{ssec:priceSchedule}),
the best slaughter day for the mean pig is not the best slaughter day 
for the whole set of pigs; assuming an all-in/all-out policy,
the best day for the herd is significantly later than the best day for the mean pig.

From the many sources of randomness that one can consider, we
have modelled only one, which we believe is the most significant:
the initial body weight. As noted in \cite{Casellas2024} and
\cite{Salgado2024}, body weight at the end of the
nursery period already presents a high degree of variability; this
variability amplifies during the fattening period, 
as the feed intake depends on weight.

However, it is computationally infeasible to simulate a 
sufficient number of random pigs and optimise the expectation
of the revenue obtained in each strategy evaluation. 
Our approach is to optimise for the
mean pig, and then simulate the growth of a large number of random pigs, 
to be fed with
the optimal energy density and amino acid ratio found for the mean pig
for each period, except that the final days of each period are reoptimsed.
In particular, a new optimal final day is obtained.
We explain in Section \ref{ssec:randomisation} how the initial weight 
distribution is computed.

Uncertainty in the final stages of growth 
can be reduced with frequent re-start of the
optimisation procedure as the pigs grow, although this demands 
the availability of measuring and controlling systems to
establish the new starting points. \cite{Jacobs-Remus2022} call for the development of 
mathematical models (eventually complemented with data-driven artificial
intelligence models) that may operate in real-time with
the monitoring equipment at the individual or small group
level. These are the decision 
support tools that may contribute to the development of 
PLF. We believe that our work is 
also a step in that direction.
 
Stochasticity to study the growth of a population has been introduced,
on different base models and with different assumptions, 
in \cite{Pomar2003}, \cite{Morel-Sirisatien2011}, and \cite{MorelSirisatienWood2012},
for example.

\section{The environmental impact}\label{sec:Impact}
Environmental impacts due to pig production come from several sources: Feed production,
feed transport, and manure.  
Feed production in the first place, and transport, are considered the main contributions 
(\cite{Andretta2021}, \cite{McAuliffe2016}). However, manure has an important 
impact at the local level. We have considered exclusively the impact of feed production 
and the manure composition, with a bias towards towards European characteristics
of the diets, although any other contribution could be easily added to the 
computations.

\subsection{Early works}\label{ssec:earlyWorks}

Environmental impacts have been addressed in several papers in relation to 
pig production and some form of comparison amongst feeding strategies. 
Early developments include
\cite{deLangeNyachotiBirkett1999} and \cite{deLangeMarty2001}. 

On the other hand, optimisation of feeding strategies, not only of diet formulation,
has been addressed in \cite{AlexanderMorelWood2004} and  
\cite{SirisatienWood2005}, in this chronological order. 

Some results are shown comparing different
diets to optimise margin in pig production. In particular, \cite{SirisatienWood2005} set up 
a combination of a growth model (that follows \cite{deLange1995}) and the classical diet problem,
and compares the use of genetic algorithms with pure random search to demonstrate that
genetic algorithms are superior in finding a good feeding strategy. 
In these papers environmental impact is not considered. 

\cite{MorelWood2005}
link a pig growth model with linear programming for diet formulation and 
a genetic algorithm to balance economic profit and nitrogen excretion, and 
practical results are shown. The qualitative conclusion is that the use of
synthetic amino acids helps in reducing the nitrogen footprint whilst keeping
reasonable profit.

\cite{MorelSirisatien2010} is a brief summary of the papers cited in the 
paragraphs above. 
It also explores the 
sensitivity of the optimisation with different weights in a linear combination of  
gross profit and nitrogen excretion, and highlights the need to introduce stochasticity
in genotype characteristics: Applying the optimal feeding of a single pig to the whole herd
results in lower profit than expected, irrespective of genotype. This coincides with our
findings in Section \ref{sec:optimisation} (see also \cite{MorelWoodSirisatien2008}).

All the aforementioned papers follow essentially the growth model of \cite{deLange1995} and 
work with digestible energy instead of net energy.

In \cite{MorelHill2013}, in addition to nitrogen excretion, volatile solid excretions 
are also introduced in the optimisation of profits. Both pollutants are converted to 
$\mathrm{CO_2}$-equivalent and then to money, so that the objective function has 
homogeneous units. Moreover, arbitrary cost coefficients on the three components 
give flexibility to the model. 

A similar idea to that of \cite{MorelHill2013} was proposed by \cite{MoraesFadel2013}
as one of the alternatives for controlling the methane emission in dairy cattle.  

\subsection{Life Cycle Assessment}\label{ssec:LCA}

To our knowledge, the first work using the Life Cycle Assessment (LCA) approach to 
quantify environmental impacts in the swine industry, linked to some sort of
optimisation criterion, is 
\cite{Mackenzie2016}. 
LCA is currently the most generally accepted methodology for the analysis of 
the impact of products through all stages of their life (\cite{McAuliffe2016},
\cite{Andretta2018}, \cite{Andretta2021}),   
despite its recognised limitations (\cite{Finkbeiner2014}).
In particular, 
many aspects influence the estimated environmental costs, such as production
systems, local characteristics, farm type, sanitary situation, and the 
quantification of these costs varies considerably amongst different studies 
(see e.g. \cite{Andretta2021} and references therein).

\cite{Mackenzie2016} consider four LCA items: Nonrenewable energy NRE, acidification potential AP, 
eutrophication potential EP and climate change (global warming) CC, 
considering both nutrient excretion and ingredient choice.
The CML\footnote{Centrum voor Milieuwetenschappen Leiden} methodology is used to normalise 
different types of impacts (\cite{Huijbregts2003}).
Then, four optimisation models are developed:
1) minimise the feed cost per kg of liveweight gain, 2) minimise feed cost
per kg liveweight gain with restriction on the ratio feed-to-liveweight gain,
or feed conversion, 
and with a fixed standard net energy value; 3) minimisation of each 
impact category NRE, AP, EP, CC; and 4) 
minimisation of the combined impact with the same weight, once normalised.
Stochasticity is considered on the value of impacts, and each model can 
be said to address to one only optimisation objective. 

\bigskip

We follow quite closely \cite{Garcia-Launay2018} in the selection of LCA categories
in the ingredients. Each ingredient contributes
a specific amount, so the total contribution of the feed can be obtained 
directly from the diet formulation. These amounts can be found in ingredient
databases, like \cite{FEDNA2013} and others.

\begin{itemize}
 \item \textbf{NRE (MJ/kg)}. Non-renewable energy consumption 
 in megaJoules per kg of product.
 \item \textbf{PD (g P/kg)}. Phosphorus demand in fertilisers and feed,
 expressed in g of phosphorus per kg of product.
 \item \textbf{CC (g $\mathbf{CO_2}$-eq/kg)}. Climate change. 
 Greenhouse gas emissions expressed in grams of carbon dioxide-equivalent 
 per kg of product. 
 \item \textbf{AP (mol $\mathbf{H^+}$-eq/kg)}. Acidification potential 
 expressed in terms of moles of $\mathrm{H^+}$ released per kg of product.
 \item  \textbf{EP (kg $\mathbf{PO_4^{3-}}$-eq/kg)}. Eutrophication potential
 expressed in g of $\mathrm{PO_4^{3-}}$ equivalent per kg of 
 product.
 \item \textbf{LC ($\mathbf{m^2yr/kg}$)}. Land competition (CML non-baseline) 
 expressed in $\mathrm{m^2\cdot \text{year}}$ per kg of product.
\end{itemize}

Concerning manure, to compute the impact per kg of feed we have on the one hand 
components that do not depend on feed intake quantity, but only on the proportion of 
ingredients in the diet; i.e. they are obtained from a data base of
ingredients: 
Faecal organic matter (OM.Faecal) is obtained directly from the table, and Carbon 
(C), Oxygen (O) and faecal hydrogen (H.Faecal) are obtained from OM.Faecal 
according to (\cite{MetcalfEddy2014}): 
\begin{align*}
\mathrm{C} &= \mathrm{0.45\cdot OM.Faecal}\\
\mathrm{O} &= \mathrm{0.46\cdot OM.Faecal}\\
\mathrm{H.Faecal} &= \mathrm{0.07\cdot OM.Faecal}
\end{align*}

On the other hand, the quantities that depend on feed intake FI, body weight 
BW, and protein deposition PD are not linear in the ingredient proportions, 
and therefore they have to be handled with more care.
It is necessary to use the day-to-day simulation of the pig growth and body 
composition, as follows. All quantities are expressed in kg.

Potassium present in the body is estimated in from the body weight BW as 
\begin{align*}
&\mathrm{K.body= 3.5918 \cdot BW^{0.8935}/1000\ kg\ \ (females)} \\
&\mathrm{K.body= 2.3087 \cdot BW^{1.0010}/1000\ kg\ \ (males)} \\
\end{align*}
(derived from Table 3 in \cite{RuizAscacibar2019}, as well as 
the phosphorus below). 
From the total potassium deposited,
\begin{equation*}
\mathrm{K.deposited = K.body_{fin} - K.body_{ini}}\ , 
\end{equation*}
during some period between two days 
'$\mathrm{ini}$', '$\mathrm{fin}$',
and the potassium contributed by the ingredients $\mathrm{K.intake}$, 
we deduce the total potassium excreted $\mathrm{K}$ per kg of feed in that
period: 
\begin{equation*}
\mathrm{K= K.intake - \frac{K.deposited}{Total.Feed.Intake}}
\end{equation*}

Similarly for the excreted phosphorus P:
\begin{align*}
\mathrm{P.body}&= \mathrm{6.3876\cdot BW^{0.9574}/1000\ kg} \\
\mathrm{P.deposited} &= \mathrm{P.body_{fin}-P.body_{ini}} \\
\mathrm{P} &= \mathrm{P.intake-\frac{P.deposited}{Total.Feed.Intake}} 
\end{align*}

For nitrogen (N), sulphur (S), and total Hydrogen (H), we follow the scheme in
Figure \ref{fig:ProtToNSH}:

\begin{figure*}[t]
\centering
\includegraphics{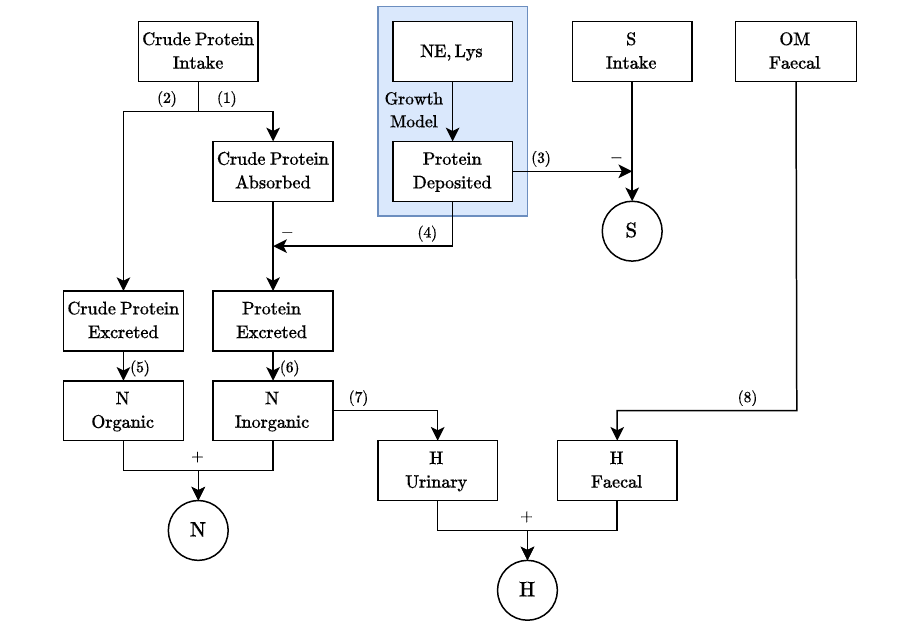}
\caption{Computation of excreted Nitrogen, Sulphur and Hydrogen. 
(1): $\text{Crude Protein Absorbed} = \text{Crude Protein Digestibility} (88\%) \times 
     \text{Crude Protein Intake}$;
(2): $\text{Crude Protein Intake} - \text{Crude Protein Absorbed}$; 
(3): $\text{S excreted} = \text{S Intake} - 16\% \times \mathrm{NtoS} \times \text{Protein Deposited}$, 
     the latter determined by the growth model as a function of energy and lysine alone.
(4): $\text{Crude Protein Absorbed} - \text{Protein Deposited}$
(5): $\text{N.Organic} = 16\% \times \text{Crude Protein Excreted}$;
(6): $\text{N.Inorganic} = 16\% \times \text{Protein Excreted}$;
(7): $\text{H.Urinary} = 21.4\% \times \text{N.Inorganic}$;
(8): $\text{H.Faecal} = 7\% \times \text{Faecal Organic Matter}$.
 }
\label{fig:ProtToNSH}
\end{figure*}
In our setting, the growth model determines the Protein Deposited as a function of net energy and 
lysine, independently of the particular ingredients ingested. The other inputs do
depend on the ingredients, and the computations are standard: 

Crude Protein Intake splits in an absorbed fraction
(the Crude Protein Digestibility, 88\%), and the fraction directly excreted (12\%). 
The absorbed fraction minus the protein deposited produces a new source of 
excreted protein in the urine. In both cases, we take 16\% as a mean proportion of 
Nitrogen excreted caused by the protein of the ingredients (\cite{AOAC1984official}).
Hydrogen is also produced at a proportion of 21.4\% of inorganic Nitrogen, 
accounting for all nitrogenous compounds present in the urine
(\cite{Baldwin1995}).

The protein deposited also retains part of the sulphur intake. We compute this
retention as 
the 16\% of protein (Nitrogen production) times a conversion constant $\mathrm{NtoS=0.0457}$ from 
Nitrogen to Sulphur (\cite{NRC2012})  
The remainder is excreted Sulphur. 

Finally, 7\% of the Faecal Organic Matter produce the faecal part of Hydrogen, 
as already mentioned.

Note that the total nitrogen excreted can be directly obtained as 
$
\mathrm{N=0.16\cdot (Crude\ Protein\ Intake - Protein\ Deposited)}.
$

\section{The optimisation objective}\label{sec:optimisation}
\subsection{Feeding strategy}
For a given number $m$ of \emph{feeding periods}, we define a 
\emph{feeding strategy} as a triple $F=(d,r,x)$, where 
$x=(x_1,\dots,x_m)$ represent the final days of each period, and 
$d=(d_1,\dots,d_m)$ and $r=(r_1,\dots,r_m)$ are the net energy densities 
(in kcal per kg of feed) and the ratio of ileal digestible lysine 
(in g per kg), respectively, provided to the pig in each period. 
Day $x_m$ is the final feeding day before shipping. All these quantities are variables 
to be optimised according to an objective function that must be formulated 
mathematically with the aspiration goal of maximising profits whilst 
minimising environmental impacts.

Our notation is partially taken from that of \cite{MorelWood2005} 
and \cite{SirisatienWood2005} and the subsequent papers by Morel, 
Sirisatien and coauthors: \cite{Sirisatien2009}, \cite{MorelSirisatien2010}, 
\cite{MorelSirisatienWood2012}, 
\cite{MorelHill2013}.

Inspired by \cite{Garcia-Launay2018} and \cite{Meda2021}, we optimise 
the feeding strategy in two phases. In the first phase, environmental 
impacts are not considered and the aim is to obtain the best strategy 
solely in terms of profit, where profit is defined simply as the 
difference between the income obtained from the meat and the total cost 
of the feed. This cost is computed using the best (least-cost) diets 
associated with the nutrients dispensed in each period and the length 
of the periods. In the second phase, the solution from the first phase 
is used as a base reference to minimise a combination of relative profits 
and relative impacts with respect to the reference, with optional 
additional restrictions.

The main difference from the works just cited is that we do not only 
optimise diets under some fixed values of $d$ and $r$. We want precisely to 
optimise these values, together with the final days $x$ of 
each period, including the final day before slaughter. The entire feeding cost 
throughout the life of the pig, the weight and body composition at the 
final day, and the slaughterhouse schedule of prices must all be 
included in the mathematical model. The value to optimise is the profit 
per day per place in the long run.

\subsection{Price schedule at the slaughterhouse}\label{ssec:priceSchedule}

We assume that the farmer gets paid when they carry their animals 
to the slaughterhouse, and that there is a base price per kg of carcass
plus some bonuses (positive or negative) depending on the animal weight
and lean percentage. This bonuses modify the base price \emph{per kg},
so that the final money earned is a discontinuous function of 
the weight. Typical bonus tables are shown in Figure \ref{fig:Bonuses}.
For instance, according to them and for a base price of $2$ \euro/kg, a pig with 
90 kg of carcass weight and lean percentage between 66\% and 67\%, 
will produce a revenue of 187.02 \euro.

The discontinuities of the price schedule are the responsible of
having discontinuities in the objective function to maximise. 
This was already observed in \cite{AlexanderMorelWood2004}.

\subsection{Diet cost, phase 1}\label{ssec:phase1}

Since environmental impacts are not considered in this phase, the 
objective function evaluated at a given strategy $(d,r,x)$ naturally 
consists of the difference between the income obtained from the meat 
and the cost of feeding, all other costs assumed constant.

Since the income is independent of the particular diet implementing 
nutrients $d$ and $r$, the diet formulation problem can be solved 
independently of the growth progress of the animal, and separately
for each period $j$, for each of the requirements $(d_j,r_j)$, $j=1,\dots,m$.

This means that for each period $j$, and denoting $y_1,\dots,y_n$ the 
proportions of the different ingredients available, we first solve
\newcommand{\plmin}[2]{%
\setlength{\arraycolsep}{2.5pt} 
\setlength{\tabcolsep}{3pt} 
\begin{tabular}{rl}
{\normalfont min} &$#1$\\[0.1cm]
{\normalfont subj. to:}  &$\left\{\begin{array}{ll} #2
\end{array} \right.$\end{tabular}}
\renewcommand{\d}{\phantom{0}}  
\newcommand{\s}{\phantom{+}} 
\let\p\phantom 
\begin{equation}\label{eq:MIP}
  \plmin{c(y) = c_1y_1+\cdots+c_ny_n}{%
  y_1+\cdots+y_n=1\ \mathrm{(proportion)} \\
  e_1y_1+\cdots+e_ny_n=d_j\ \mathrm{(energy\ balance)} \\
  \ell_1y_1+\cdots+\ell_ny_n = d_j\cdot r_j\ \mathrm{(lysine\ balance)}}
\end{equation}
\noindent
plus all other pertinent constraints concerning other essential 
amino acids (set to a fixed proportion with respect to lysine
for a ``balanced diet''),
minima and maxima of minerals, and possibly others such as minimum or 
maximum quantities of specific ingredients or combinations of ingredients, 
constraints on the number of different ingredients, or requirements for 
a minimum number of particular ingredients. In general, this is a Mixed 
Integer-Linear Programming problem and can be solved exactly and efficiently 
due to its moderate dimensionality.

\subsection{Optimal feeding strategy, phase 1}

If $c^*(d_j,r_j)$ is the cost per kg of the optimal diet for period $j$ and
$\mathrm{FI}_j$ is the total intake in that period (in kg), 
then the total feeding cost is
\begin{equation*}
\mathrm{FeedCost}(d,r,x) =\sum_j \mathrm{FI}_j\cdot c^*(d_j,r_j)
\end{equation*}

Let $\mathrm{Income}(d,r,x)$ be the income received at the slaughterhouse. 
The final profit per day is given by
\begin{equation*}
\mathrm{Profit}(d,r,x) = 
\frac{\mathrm{Income}(d,r,x) - \mathrm{FeedCost}(d,r,x)}{x_m + \mathrm{ReplaceDays}}
\end{equation*}
where $\mathrm{ReplaceDays}$ represents the gap days required between 
the end of one herd and the reception of the next, when the barns are 
empty.
We then aim to find
\begin{equation*}
\max_{d,r,x} \mathrm{Profit}(d,r,x)
\end{equation*}
over the set of feasible combinations of $d=(d_1,\dots,d_m)$, 
$r=(r_1,\dots,r_m)$ and $x=(x_1,\dots,x_m)$. To reduce the search space, 
the final days $x$ can be restricted to a subset of $0<x_1<\cdots<x_m$. 
For example, allowing changes of nutrients only at the start of a week 
means requiring each $x_j$ to be a multiple of $7$, except the last one. 
Moreover, $x_m$ will not extend much beyond $120$ days, as the profit 
begins to decline. 

\begin{figure}[t]
\includegraphics[scale=0.6]{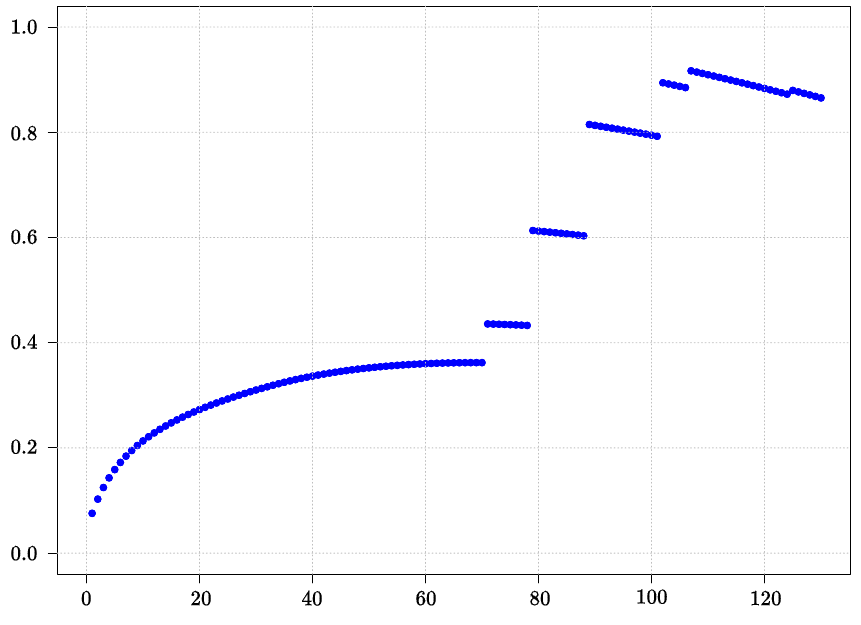}
\caption{Profit per day per pig as a function of the final day of feeding}
\label{fig:ProfitPerDay}
\end{figure}

The maximisation of profit can be broken down as:
\begin{equation}\label{eq:maxmaxmax}
\max_{d,r} \max_{x_1,\dots,x_{m-1}} \max_{x_m} \mathrm{Profit}(d,r,x)
\end{equation}
This means that, first, with fixed $d$, $r$ and $x_1,\dots,x_{m-1}$, 
the profit per day is evaluated for each possible final day. The typical shape 
of this function of $x_m$ is shown in Figure \ref{fig:ProfitPerDay}.
The discontinuities observed are due to the discontinuities in the 
slaughterhouse prices, as mentioned before. An ideal pig following exactly the growth model 
that led to this graph will yield the maximum possible profit per day 
around day 107. Pigs performing better than the ideal pig will return 
slightly less profit, as they behave as having been kept for more days
than necessary; 
however, pigs performing worse will return \emph{much less} profit, as they
have not achieved the last jump or jumps in Figure \ref{fig:ProfitPerDay}. As we 
will see later, stochasticity comes into play and makes the ideal final 
day for a whole herd later than that for the ideal pig.

The computational cost of obtaining the optimum day $x_m$ is negligible, 
as it amounts to simulating the growth of the pig until a fixed 
maximal day.

In the intermediate step of (\ref{eq:maxmaxmax}), several combinations of days $x_1<\cdots<x_{m-1}$ 
must be tried, which is more or less costly depending on the number of 
periods $m$ and the restrictions imposed on the values of $x_j$. For example, with 
three periods and seven days as the minimum duration per period, there 
are 136 combinations to try, requiring this number of growth simulations. 
Exhaustive search is still feasible, although more intelligent search 
strategies can be implemented.

At the top level, vectors $d$ and $r$ are to be optimised. These 
quantities should be considered continuous, hence a continuous optimisation algorithm 
is needed. The number of variables is twice the number of periods, i.e. $2m$.
Since the details are common to phases 1 and 2, we leave them 
for Section \ref{ssec:Optdr} below.

\subsection{Diet cost, phase 2}

We term the solution of phase 1, where environmental impacts are disregarded, 
the \emph{reference solution}. In phase 2, the function to optimise is the 
same, except that the optimal diets will be computed differently to account 
for the impacts.

First assume for simplicity that there is only one feeding period, so that 
there is only one diet to be determined in phase 2, for fixed values
of $d$, $r$ and $x$.
The reference solution determines the corresponding \emph{reference diet} 
$y^{\mathrm{ref}}$,
its associated least cost $c^{\mathrm{ref}}:=c(y^{\mathrm{ref}})$, 
and the \emph{reference impact} amounts $\mathrm{NRE^{ref}, PD^{ref}}$, etc 
incurred by the reference diet.
For brevity, we denote $\mathrm{I}^{\mathrm{ref}}_{k,i}$ the $k$-th impact 
contributed per kg of ingredient $i$, and 
$\mathrm{I}^{\mathrm{ref}}_k=\sum_i y^{\mathrm{ref}}_i\cdot\mathrm{I}^{\mathrm{ref}}_{k,i}$ 
the $k$-th impact of the mixture, per kg of feed.
The total $k$-th impact over the whole period will be $\mathrm{I}^{\mathrm{ref}}_k
\cdot \mathrm{FI^{ref}}$, where $\mathrm{FI^{ref}}$ is the total feed intake of the
reference solution.

A new dimensionless formulation program can be set up as follows:
Let $y=(y_1,\dots,y_n)$ be a feasible point of the diet problem
(\ref{eq:MIP}), and let $\mathrm{I}_{k}(y)$ be the 
$k$-th impact per kg contributed by mixture $y$.

A linear combination 
\begin{equation}\label{eq:Iphase2}
\mathrm{I}(y) = \sum_k \beta_k\cdot 
\frac{\mathrm{I}_{k}(y)}{\mathrm{I}^{\mathrm{ref}}_k}
\end{equation}
with arbitrary modelling weights $\beta_k$ represents the  
impact of $y$ as a dimensionless quantity. 
It is assumed that $\sum_k\beta_k = 1$, as usual. Consider also 
the proportion of costs 
\begin{equation}\label{eq:Cphase2}
\mathrm{C}(y) = \frac{c(y)}{c^{\mathrm{ref}}}
\end{equation} 
and finally 
the linear combination 
\begin{equation}\label{eq:objFunc}
f(y) = (1-\alpha)\cdot \mathrm{C}(y) + \alpha\cdot \mathrm{I}(y)
\end{equation}
with an arbitrary parameter $\alpha \in [0,1]$. 

The synthesis function $f$ is a classical approach to replacing a 
multiobjective optimisation problem with a single-objective one. Other 
options will be discussed in Section \ref{sec:discussion}. Inevitably, 
there are modelling choices implicit in the weights $\alpha$ and $\beta$, 
but this setting allows the parametric study of the optimal solution when 
the weights change, which provides insights into the relationship between 
profit and impacts. Such study may help in establishing recommendations 
or regulations for the sector, or suggesting marketing strategies.

As noted in \cite{Garcia-Launay2018}, the overall reduction of impacts 
is compatible with the increase of some individual impacts. To avoid this 
pollution transfer phenomenon, where reduction of one impact leads to an 
excessive increase of another, a set of constraints of the type 
\begin{equation}\label{eq:quotas}
\mathrm{I}_k(y) / \mathrm{I}^{\mathrm{ref}}_k \le q_k
\end{equation}
can be added. The 
constant $q_k=1.05$ is used in \cite{Garcia-Launay2018} for all $k$, thus 
allowing only a 5\% increase of every particular pollutant; 
they also include a similar restriction 
on the diet cost, $c(y)/c^{\mathrm{ref}}\le q_0$, which we consider 
more optional.
However, the undesirable increase of a pollutant can be controlled through 
the coefficients $\beta$; including more hard constraints increases the 
possibility of ending up with a non-feasible diet problem, depending on the 
ingredients at hand, and it is less efficient computationally. 

\bigskip

So far, this is essentially \cite{Garcia-Launay2018} formulation 
with impacts referring to the LCA of ingredient production. We extend 
this setting in several directions: First, we also consider impacts due to manure. 
These impacts depend not only on the diet composition but also on the actual 
feed intake. That is why its introduction into the usual 
diet formulation problem is not straightforward. Secondly, we do not fix the values of $d$ and $r$ 
in either phase 1 or phase 2. Finally, we allow for more than one
feeding period, and the final day of each period, including the very last day in the farm, 
are also decision variables.

It may happen that the diet price be cheaper after including impacts than
before. But of course the profit will be less for sure. 

\bigskip

Let us first incorporate impacts due to manure, still assuming one only 
feeding period. Strictly speaking, these environmental impacts are not linear 
in the ingredient proportions, 
because we must subtract from the intake the 
amount retained in the body. 

As a specific example, take the case of Potassium. Let $\mathrm{K.int}(y)$
be the potassium per kg contributed by diet $y$. Since the energy density $d$
is fixed in the diet subproblem, the feed intake on day $t$ can be seen
here as a function only of the live weight $w(t)$
that day; we may write $\mathrm{FI}(w(t))$. The potassium
deposited in the body is also a function $\mathrm{K.dep}(w(t))$.
Thus, the total potassium excreted during the pig's life can be therefore
computed as 
\begin{equation*}
\mathrm{K.exc}(y)=\sum_{t}
\Big[\mathrm{FI}(w(t))\cdot \mathrm{K.int}(y)-\mathrm{K.dep}(w(t))\Big]
\end{equation*} 
for $t$ from the first to the final fattening day. The same is done
for the other manure impacts: H.urinary, P, N, S.

There are two options to formulate the objective function (\ref{eq:objFunc})
for the diet formulation problem:
optimise per kg of feed, or for total feed consumed. They are obviously 
equivalent if only ingredient impacts are considered. But not in case we
introduce manure. Since the second option looks more logical and leads to simpler formulae,
we adopt them here and leave to Section \ref{sec:discussion} the discussion
of the alternative.  

Let $\mathrm{FI}$ be the total feed intake determined by strategy 
$(d,r,x)$, and $\mathrm{FI^{ref}}$ the corresponding intake of the 
reference strategy. Then, the objective function for the diet formulation 
problem can be written
\begin{equation}\label{eq:objFuncMan}
f(y) = (1-\alpha)\cdot \mathrm{C}(y) + \alpha\cdot \big(\mathrm{I}(y) + \mathrm{J}(y)\big)
\end{equation}
with
\begin{equation}\label{eq:CyIy}
\mathrm{C}(y) =  
\frac{c(y)\cdot \mathrm{FI}}{c^{\mathrm{ref}}\cdot \mathrm{FI}^\mathrm{ref}}
\ ,\quad
\mathrm{I}(y) = \sum_{k\in\text{\scriptsize ING}} \beta_k\cdot 
\frac{\mathrm{I}_{k}(y)\cdot \mathrm{FI}}{\mathrm{I}^{\mathrm{ref}}_k\cdot \mathrm{FI}^\mathrm{ref}}
\end{equation}
and 
\begin{equation}\label{eq:Jy}
\mathrm{J}(y) = \sum_{k\in\text{\scriptsize MAN}} \beta_k\cdot 
\frac{
\mathrm{FI}\cdot \mathrm{k.int}(y) - \mathrm{k.dep}}{
\mathrm{FI^{ref}}\cdot \mathrm{k.int^{ref}} - \mathrm{k.dep^{ref}}
}\ ,
\end{equation}
where $\text{\small ING}$ and $\text{\small MAN}$ are the sets of ingredients
and of manure impacts respectively, and $\mathrm{k.int}$ and $\mathrm{k.dep}$ are
the quantities consumed and deposited of impact $k$. 
Function (\ref{eq:objFuncMan}) is linear in $y$ plus a constant; thus the
new diet problem can be efficiently solved as well. 
Bounds as in (\ref{eq:quotas})
can be imposed in a similar way.  

\bigskip

Suppose now that there are $m$ feeding periods. This value is chosen in advance
as a parameter and is fixed for the whole optimisation process. Essentially, 
the above procedure for diet optimisation given a feed strategy $(d,r,x)$ has
to be repeated for each period. The only caveat is that in phase 2 the final days of
each period in the reference solution are fixed, and are in general different from 
the current vector $x$. To compare in a fair way the diets we consider the final
days $x$ in both solutions, mixing different periods of the reference solution:
Formulae (\ref{eq:objFuncMan})-(\ref{eq:Jy}) 
are still valid for each period determined by $x$, provided all quantities with the
$\mathrm{ref}$ superscript are also understood as referring to the periods 
determined by $x$.

\subsection{Optimisation of energy and lysine}\label{ssec:Optdr}

This applies to both phase 1 and phase 2. The outmost variables $(d,r)$ in 
(\ref{eq:maxmaxmax}) have to be optimised.
The evaluation of each strategy $(d,r)$ involves the maximisation in variables
$x_1, \dots, x_{m-1}$,
and each evaluation of $(x_1,\dots,x_{m-1})$ in turn involves the maximization
in $x_m$. In case of only one feeding period, the intermediate step is
skipped. 

The objective function is of black-box class: There is no an explicit
formula in terms of its variables. It can only be queried for its value at a
given point. Hence, no gradients are available, except by costly approximations
involving many function evaluations, which is not efficient. 

We have essentially used the well-known and widely used Nelder--Mead algorithm (original version
by \cite{NelderMead1965}) as implemented in the GNU Scientific Library 
(\cite{Galassi2021}). This algorithm considers a \emph{simplex} of points 
in the space $\Reals^{2m}$ where the variables $(d,r)$ live, that means,
a set of $2m+1$ points in $\Reals^{2m}$ not contained in any linear subspace of lower
dimension.
Starting from an initial
such simplex, the worst point in terms of the objective function $f$ is replaced
by a better point according to given rules, which may change its shape and size. 
In case no better point
can be found with these rules, the simplex is shrunk towards the better point 
so far (the length of the edges reduced in half) and the process continues. 
The simplex evolves in this way, moving towards better regions in 
the $(d,r)$-space. Eventually, the simplex size falls below a given tolerance 
threshold, and the algorithm halts. The best point visited in this process
is the output of the algorithm. Details can be found, for instance, in \cite{NocedalWright2006}.
 
The algorithm is designed to seek local optima for the optimisation of continuous 
functions without constraints. Therefore we have to address several difficulties
that appear in our case, and that may require manual intervention:

1) Given $(d,r)$, the diet problem can be infeasible; we have therefore
implicit constraints, that depend on the  ingredients available. 
A point $(d,r)$ is detected as infeasible only when the algorithm tries to evaluate it.
However, the rules of Nelder-Mead algorithm ensures that if a simplex is made
of all-feasible points, the next simplex will also be made of all-feasible 
points. The difficulty thus
rest only in the feasibility of the initial simplex.

2) An initial simplex should be given. In our software, we ask the user for 
and initial starting point $(d,r)$, and then the initial simplex
is automatically built with the initial point as one of its vertices.
If one of the vertices of the initial simplex is infeasible, another
initial point is asked for. This can be a problem if the set of ingredients
or the imposed constraints to the diet problem are too restrictive.

3)   
Since the algorithm performs a local search and will stop near a local
minimum, better strategies may exist in a different region of the search
space. This cannot be improved, and the best workaround is to start
the search from several different initial points. User knowledge should help
in the choice of those points. Alternatively, a multistart method can
be implemented (\cite{LuersenLeRicheGuyon2004}).

4)
The objective function is discontinuous 
due to the price schedule at the slaughterhouse. The discontinuities were
already studied in \cite{Sirisatien2009} or \cite{Morel-Sirisatien2011}.
It is known that the Nelder-Mead algorithm is essentially unaffected by moderate
discontinuities of the objective function, as it is the case here, as long
as the termination criterion does not involve function values, but
only simplex size.  

\bigskip

The number of periods is the main influence
in the run time of the whole optimisation. Each new period adds
two more variables to the search space, and the dependence of run time with respect
to dimension is exponential.

\subsection{Randomisation}\label{ssec:randomisation}
It is computationally infeasible, at least on an high-end personal computer, to randomise
the whole optimisation algorithm. That means, to simulate a sufficiently large herd of
pigs and compute its mean profit for each feeding strategy $(d,r,x)$ to evaluate. Instead, we find 
the optimal values $d^*, r^*, x^*$ for a single ideal pig 
(the one whose growth parameters are exactly those used)
and then, with this particular $d^*, r^*$, 
We reasses the final $x^*_1,\dots,x^*_{m-1}$, 
of each period using 
a large herd of simulated pigs with randomised parameters.

Stochasticity in growth models was already proposed in \cite{Pomar2003}, 
where the randomised parameters are the body protein, the body ratio lipid to
protein and a maturity parameter correlated with the body protein.
In \cite{Morel-Sirisatien2011}, \cite{SirisatienThesis2011}, and \cite{MorelSirisatienWood2012} 
the parameters $\mathrm{PD_{max}}$ and $\mathrm{minLP}$ and the proportion $p$ of
feed intake with respect to ad libitum intake in ideal conditions are modelled
as a Gaussian 3-dimensional distribution, where $p$ is (weakly) positively correlated
with  $\mathrm{PD_{max}}$ and 
$\mathrm{minLP}$, and the latter two are negatively correlated. 
We do not have enough data at our disposal to estimate these distributions. But could
be easily incorporated into the randomisation final step, as it is computationally 
very cheap.

\section{Computational methods and tools}\label{sec:computational}

There are several tools publicly available for simulating pig growth and the
economic yield. We mention here three of them; only the last one 
addresses automatic optimisation. 

\begin{description}[leftmargin=0pt]
\item[TPPM:] 
The Teagasc Pig Production Model, distributed freely as an Excel 
spreadsheet, and  documented in \cite{TEAGASC2019}), was developed by the 
Irish Agriculture and Food Development Authority. It is
an integrated farm management system: It allows the user to input herd information, including
mortality rates, and all costs not related to the feeding (bio-economic modelling). 
Final day and measured weekly weights have to be input.
Growth is computed by a fixed Gompertz curve adjusted to particular Irish genotype.
Farrow-to-finsih Irish pig farms. Some stochasticity incorporated, for example in feeding costs,
mortality and litters per sow.

\item[INRAporc:] INRAporc is a model and software tool developed by the French
Institut National de Recherche pour l’Agriculture, l’Alimentation et l'Environnement (INRAE), 
and documented mainly in \cite{vanMilgen2008}. It is intended to be used
by nutritionists, and for teaching purposes. It works as a desktop application, 
and it is commercialised with a three-tier license options. 

The model transforms dietary nutrients 
into protein and lipid, allowing to predict body weight and lean percentage. We have taken 
from this model the formula for lean percentage computations, as well as 
the conversion from empty to live body weight. 
The software is able to calibrate model parameters from user raw data, but it does not compute
least-cost diets, and feed intake must also be input by the user.

\item[BaconMax:]The main inspiration of our approach is given by BaconMax, 
developed in Massey Unversity, New Zealand, a desktop application
used for the results presented in \cite{SirisatienWood2005}, 
\cite{MorelSirisatien2010}, \cite{AlexanderMorelWood2004},
without environmental impacts, and expanded as described in \cite{MorelHill2013} to account
for nitrogen and volatile solid excretion.

It combines least-cost formulations with grow modelling to maximise
profitability. BaconMax allows multiperiod feeding strategies (with fixed end days), 
and optimises the strategy
using Genetic Algorithms with a random initial population.

BaconMax introduces stochasticity in the parameters minLP and PDmax
(taken as constant) and in a feed intake proportion, with appropriate
correlations. 
\end{description}

\bigskip

The computing tool we are developing is a web application that can be run locally or 
remotely, and that embeds the growth model, a least-cost diet formulator, and the optimisation
procedure to find the combination of net energy, lysine, and final days of  
periods yielding maximum profit. 

The main programming language is R, with C++ routines for the more computationally intensive parts; 
the Nelder-Mead algorithm is coded in C++, and makes use of the \verb|nmsimplex2| routine
of the GNU Scientific Library (GSL). 
The linear programming submodule to compute the least-cost diets makes use
of the GNU Linear Programming Kit (GLPK), called from R through the package \verb|rglpk|. 
All these components are open source.

At start up, the application reads spreadsheets containing the growth parameters
of all genotype/sex available (tables of Figures \ref{fig:commonConst} and \ref{fig:specConst}), 
the nutritional requirements (e.g. amino acid proportions, minimum calcium, etc), 
the bonuses per weight
and lean percentage at the slaughterhouse (Figure \ref{fig:Bonuses}), and the table 
of ingredients with their nutritional and environmental impact features. 
All of these data can thus be changed by just modifying the spreadsheets
before launching the application. The user may change the growth parameters also
from the user interface (GUI). 
 
The user can also modify through the GUI the default values of: number of feeding periods,
minimum days of a period, the down time between herds, and the maximum days of
growth simulation. Also, the user should input the price of a weaner pig, and the reference
price upon which the bonuses are applied, as well as the carcass yield.

The application allows optimising for a mixture of genotypes or sexes, in case
the are going to be fed with the same diets. The user will input the proportion
of each category constituting the herd. 

The optimisation objective can be configured in several fields containing 
the parameters $\alpha$, $\beta_k$ and $q_k$ of Section \ref{sec:optimisation}.

The optimisation procedure can also be fine-tuned by declaring a maximum number
of iterations, a final tolerance, and the initial simplex size for the Nelder-Mead
algorithm. Since these are technicalities, sensible default values are provided.
The initial value of energy and lysine proportion for the algorithm can also be 
modified. As will be discussed in Section \ref{sec:discussion}, different initial
values can lead to different solutions. 

We emphasise that growth model, input/ouput, diet formulation, and optimisation are
independent modules, and they can be updated or replaced should the need arises,
without affecting the others. See the discussion about alternatives.

\section{Results}\label{sec:results}
Experiments and results refer to a Piétrain Halothane-negative (NN) breed.

\begin{figure}
\centering
\small
\begin{tabular}[t]{l r}
\hline
Constant  & Value \\
\hline
$\mathrm{a_{E}}$ & 174 \\
$\mathrm{b_{E}}$ & 0.60 \\
$\mathrm{a_{L}}$ & 0.071 \\
$\mathrm{b_{L}}$ & 0.75 \\
$k_1$ & 5.7 \\
$k_2$ & 9.6 \\
$\mathrm{efLys}$ & 0.72 \\
$\mathrm{LysToProt}$ & 70 \\  
$\mathrm{a_{ash}}$ & 0.189 \\
$\mathrm{a_{BW}}$ & 1.1217 \\
$\mathrm{b_{BW}}$ & 0.9860 \\
\hline
\end{tabular}
\caption{Common constants taken from the literature}\label{fig:commonConst}
\end{figure}

Parameters cited in Section \ref{sec:growthModel} that we have taken from the literature 
(see Figure \ref{fig:commonConst}):

\begin{description}[partopsep=0pt, topsep=2pt, parsep=0pt, itemsep=2pt, 
labelwidth=.8em, leftmargin=1.5em, labelsep=0.5em]
\item[\rm $\mathrm{a_{E}}$\,:] We use the mean value obtained by \cite{Zhang2014}
(other values: \cite{vanMilgen1998}: 167, \cite{Noblet1994}: 179)
\item[\rm $\mathrm{b_{E}}$\,:] Taken from \cite{Noblet1994} and \cite{vanMilgen1998}. 
\item[\rm $\mathrm{a_{L}}$, $\mathrm{b_{L}}$\,:] From \cite{NRC2012}.
\item[\rm $k_1$, $k_2$\,:] From \cite{vanMilgenQuiniouNoblet2000} and \cite{Noblet2004}.
\item[\rm $\mathrm{efLys}$\,:] From \cite{vanMilgen2015}.
\item[\rm $\mathrm{LysToProt}$\,:] From \cite{Fuller1990}.  
\item[\rm $\mathrm{a_{ash}}$\,:] From \cite{Noblet1994}.
\item[\rm $\mathrm{a_{BW}}$, $\mathrm{b_{BW}}$\,:] Taken from \cite{vanMilgen2008}.
\end{description}

\begin{figure}
\centering
\small
\begin{tabular}[t]{l r r}
\hline
 & Female & Male \\
\hline
$\mathrm{a_{FI}}$ & 2.393 & 2.495 \\
$\mathrm{b_{FI}}$ & -3.493	& -3.600 \\
$\mathrm{c_{FI}}$ & 0.906 & 0.915 \\
$\mathrm{minLP}$	& 0.541 & 0.437 \\ 
$A$ &  170.168 & 193.331 \\
$D$ & 0.987 & 0.987 \\
$\mathrm{a_{wat}}$ & 4.950 & 4.930 \\
$\mathrm{b_{wat}}$ & 0.900 & 0.905 \\
\hline
\end{tabular}
\caption{Specific constants of the genotype studied}\label{fig:specConst}
\end{figure}

\bigskip

Figure \ref{fig:specConst} tabulates the specific constants 
obtained from experimental data for the genotype presented here: 
\begin{description}[partopsep=0pt, topsep=2pt, parsep=0pt, itemsep=2pt, 
labelwidth=.8em, leftmargin=1.5em, labelsep=0.5em]
\item[\rm $\mathrm{a_{FI}}$, $\mathrm{b_{FI}}$, $\mathrm{c_{FI}}$\,:] Nonlinear least squares adjustment to the
Bridges curve.
\item[\rm $\mathrm{minLP}$\,:] Observed relation between lipids and protein at the start of the growing phase, 
via Computer Tomography (CT), for this particular genetic line.
\item[\rm $A$, $D$\,:] Nonlinear least-squares adjustment to the Gompertz curve.
\item[\rm $\mathrm{a_{wat}}$, $\mathrm{b_{wat}}$\,:] Estimated indirectly using CT as the difference
of the empty body weight and the remaining components, with a sample of 48 pigs and three CT each.
\item[\rm $a_{bp}$, $b_{bp}$, $c_{bp}$\,:] Estimated from the lean percentage observed through CT at
different ages, calibrating previously with CT and dissections at the slaughterhouse. 
\end{description}

Data about ingredient nutrients and the environmental impacts are taken from the Spanish 
FEDNA tables (\cite{FEDNA2013}).

\bigskip

Additionally, we take a carcass yield of 75\%, which is reasonable for our genotype,
although this conversion depends on what is 
considered as ``the carcass'' at the slaughterhouse.
Carcass base price was set to
 1.80\euro/kg (corresponding to 1.35\euro/kg live weight), taken from
 Mercolleida, the reference pig market in Spain, in September 2026.

The table of weight bonus and lean bonus used in the computations is in Figure \ref{fig:Bonuses}, 
taken also from real data. We have taken 46\euro\ as weaner pig price, 7 minimum days per period, 
and 7 down time days. 

Mean initial weight of 24.028 kg for males and 24.073 kg for females, 
with a variation coefficient of 0.175.    

Assumed ideal sanitary and climatological conditions.

\bigskip

Figure \ref{fig:ResultsStrategies} shows 
the results comparing different sex compositions, different number of periods and different 
weights for the of impacts (no impacts $\alpha=0$, impacts weighted at $\alpha=55\%$, all equal; 
at 55\% only manure $\gamma=1$). Ingredient impacts were weighted as $25\%$ for Climate Change,
and 15\% for the other five.

\begin{figure}
\centering
\small
\hfill
\begin{tabular}[t]{r r}
\hline
Weight  & Bonus \\
(kg) & (€/kg) \\
\hline
0--57 & -0.85 \\
57--62 & -0.75 \\
62--68 & -0.50 \\
68--75 & -0.20 \\
75--78 & -0.05 \\
78--87 & \phantom{-}0.00 \\
87--95 & \phantom{-}0.015 \\
95--98 & \phantom{-}0.00 \\
98--104 & -0.01 \\
104--108 & -0.03 \\
108--113 & -0.05 \\
113--118 & -0.10 \\
118--\phantom{999} & -0.15 \\
\hline
\end{tabular}
\hspace{1cm}
\begin{tabular}[t]{r r}
\hline
Lean & Bonus \\
(\%) & (€/kg) \\
\hline
0--56 & -0.036 \\
56--57 & -0.027 \\
57--58 & -0.018 \\
58--59 & -0.009 \\
59--60 & \phantom{-}0.000 \\
60--61 & \phantom{-}0.009 \\
61--62 & \phantom{-}0.018 \\
62--63 & \phantom{-}0.027 \\
63--64 & \phantom{-}0.036 \\
64--65 & \phantom{-}0.045 \\
65--66 & \phantom{-}0.054 \\
66--67 & \phantom{-}0.063 \\
67--68 & \phantom{-}0.072 \\
68--100 & \phantom{-}0.081 \\
\hline
\end{tabular}
\hfill\hfill

\caption{Typical bonuses on the base price for weight and lean percentage}
\label{fig:Bonuses}
\end{figure}

\newcolumntype{?}{!{\vrule width 1pt}}
\begin{figure*}[!t]
\centering
\footnotesize
\renewcommand{\arraystretch}{1.2}
\setlength{\extrarowheight}{0.8pt}
\begin{tabular}{|>{\centering\arraybackslash}m{1cm}|>{\centering\arraybackslash}m{1cm}|>{\centering\arraybackslash}m{1.3cm}?>{\centering\arraybackslash}m{2.3cm}|>{\centering\arraybackslash}m{2.3cm}|>{\centering\arraybackslash}m{1.5cm}|>{\centering\arraybackslash}m{1cm}|}
\hline
Type & Periods & Impacts & d & r & x & Profit \\
\noalign{\hrule height 1pt}
\multirow[c]{9}{=}[2ex]{Females} & \multirow[c]{3}{=}{1} & $\alpha=0$ & 2338 & 4.20 & 126 & .395 \\
\cline{3-7}
 &  & $\alpha=0.55$\newline $\gamma=0.5$ & 2338 & 4.20 & 127 & .386 \\
\cline{3-7}
 &  & $\alpha=0.55$\newline $\gamma=1$ & 2338 & 4.21 & 125 & .395 \\
\cline{2-7}
 & \multirow[c]{3}{=}{2} & $\alpha=0$ & 2229\,-\,2418 & 4.55\,-\,3.40 & 56\,-\,127 & .408 \\
\cline{3-7}
 &  & $\alpha=0.55$\newline $\gamma=0.5$ & 2426\,-\,2282 & 4.29\,-\,3.51 & 70\,-\,130 & .391 \\
\cline{3-7}
 &  & $\alpha=0.55$\newline $\gamma=1$ & 2415\,-\,2300 & 4.29\,-\,3.59 & 56\,-\,124 & .403 \\
\cline{2-7}
 & \multirow[c]{3}{=}{3} & $\alpha=0$ & 2377\,-\,2258\,-\,2442 & 4.47\,-\,4.14\,-\,3.10 & 42\,-\,70\,-\,130 & .407 \\
\cline{3-7}
 &  & $\alpha=0.55$\newline $\gamma=0.5$ & 2437\,-\,2354\,-\,2268 & 4.47\,-\,3.78\,-\,3.31 & 49\,-\,91\,-\,130 & .345 \\
\cline{3-7}
 &  & $\alpha=0.55$\newline $\gamma=1$ & 2427\,-\,2342\,-\,2290 & 4.44\,-\,3.86\,-\,3.37 & 49\,-\,84\,-\,130 & .349 \\
\noalign{\hrule height 1pt} 
\multirow[c]{9}{=}[2ex]{Males} & \multirow[c]{3}{=}{1} & $\alpha=0$ & 2390 & 4.20 & 123 & .477 \\
\cline{3-7}
 &  & $\alpha=0.55$\newline $\gamma=0.5$ & 2433 & 4.24 & 119 & .463 \\
\cline{3-7}
 &  & $\alpha=0.55$\newline $\gamma=1$ & 2366 & 4.15 & 125 & .475 \\
\cline{2-7}
 & \multirow[c]{3}{=}{2} & $\alpha=0$ & 2379\,-\,2446 & 4.43\,-\,3.37 & 70\,-\,122 & .489 \\
\cline{3-7}
 &  & $\alpha=0.55$\newline $\gamma=0.5$ & 2445\,-\,2404 & 4.33\,-\,3.40 & 70\,-\,120 & .478 \\
\cline{3-7}
 &  & $\alpha=0.55$\newline $\gamma=1$ & 2295\,-\,2510 & 4.43\,-\,3.39 & 70\,-\,121 & .488 \\
\cline{2-7}
 & \multirow[c]{3}{=}{3} & $\alpha=0$ & 2376\,-\,2404\,-\,2444 & 4.61\,-\,3.95\,-\,3.19 & 42\,-\,84\,-\,121 & .496 \\
\cline{3-7}
 &  & $\alpha=0.55$\newline $\gamma=0.5$ & 2360\,-\,2481\,-\,2438 & 3.97\,-\,4.41\,-\,3.33 & 7\,-\,84\,-\,130 & .406 \\
\cline{3-7}
 &  & $\alpha=0.55$\newline $\gamma=1$ & 2448\,-\,2215\,-\,2429 & 4.70\,-\,4.06\,-\,3.35 & 63\,-\,84\,-\,130 & .432 \\
\noalign{\hrule height 1pt} 
\multirow[c]{9}{=}[2ex]{Mixed} & \multirow[c]{3}{=}{1} & $\alpha=0$ & 2340 & 4.29 & 125 & .433 \\
\cline{3-7}
 &  & $\alpha=0.55$\newline $\gamma=0.5$ & 2339 & 4.26 & 126 & .425 \\
\cline{3-7}
 &  & $\alpha=0.55$\newline $\gamma=1$ & 2339 & 4.25 & 124 & .435 \\
\cline{2-7}
 & \multirow[c]{3}{=}{2} & $\alpha=0$ & 2380\,-\,2437 & 4.42\,-\,3.45 & 63\,-\,122 & .449 \\
\cline{3-7}
 &  & $\alpha=0.55$\newline $\gamma=0.5$ & 2276\,-\,2495 & 4.68\,-\,3.40 & 63\,-\,124 & .443 \\
\cline{3-7}
 &  & $\alpha=0.55$\newline $\gamma=1$ & 2438\,-\,2250 & 4.19\,-\,3.89 & 49\,-\,126 & .433 \\
\cline{2-7}
 & \multirow[c]{3}{=}{3} & $\alpha=0$ & 2373\,-\,2407\,-\,2444 & 4.52\,-\,3.88\,-\,3.19 & 42\,-\,84\,-\,123 & .452 \\
\cline{3-7}
 &  & $\alpha=0.55$\newline $\gamma=0.5$ & 2260\,-\,2397\,-\,2207 & 4.66\,-\,3.39\,-\,4.15 & 77\,-\,126\,-\,130 & .381 \\
\cline{3-7}
 &  & $\alpha=0.55$\newline $\gamma=1$ & 2438\,-\,2390\,-\,2252 & 4.73\,-\,3.89\,-\,3.30 & 49\,-\,105\,-\,130 & .391 \\
\hline
\end{tabular}
\caption{Results of the computational experiments for three sex compositions only males, only females, and
mixed at 50\%; one, two or three periods; and in each case, three different impact treatment: no impacts
($\alpha=0), $impacts weighted at $\alpha=0.55$ with equal weights between ingredients and manure, 
and impacts weighted at $\alpha=0.55$ with only manure penalisation ($\gamma=1$).
The columns $d$, $r$, and $x$ show the optimal values of net energy, 
lysine proportion, and days of change for each period. The last column shows the corresponding profit.}
\label{fig:ResultsStrategies}
\end{figure*}

\section{Discussion}\label{sec:discussion}

The methodology described is modular. Optimisation objective,
growth model and evaluation of impacts can be changed independently
to consider other alternatives, and this is reflected as well in the modularity 
of the software built. In this section we discuss some of these alternatives,
and the limitations of the present work. 

\subsection{On the optimisation}

The mathematical formalisms known as multiobjective programming 
or goal programming hide a fundamental limitation: It is not possible to optimise two or more
functions $f_1(x), \dots, f_n(x)$ at the same time. A Pareto efficient solution (one that cannot
be modified without worsening one of the objectives) leaves us with a multiplicity of options,
and a final additional criterion has to be employed. The set of Pareto solutions
can be in principle parametrised in the space of values of the $n$ functions, allowing to analyse 
the sensitivity of the objectives
to changes in these parameters, and eventually providing rational explanations
and scientific insight. But ultimately, specific parameters, i.e. 
a specific solution, have to be chosen to yield useful results, at least at the level of the final
user (policy maker and farmer). 

As a simple example, \cite{PomarDubeau2007} propose a linear programming 
formulation in which the usual objective function $\sum_i c_i x_i$, where $x_i$ and $c_i$ are
the proportion and cost of ingredient $i$ in the diet, is replaced by 
$\sum_i (c_i+\beta r_i) x_i$, where $r_i$ is the phosphorus content of ingredient $i$, and $\beta$ is 
an arbitrary parameter. The \emph{synthesis function} thus constructed reduce
multiobjective programming to parametric ordinary optimisation. In this linear case,
identifying the values $\beta$ where the basis solution changes allows to compute the marginal 
reduction of phosphorus 
at those critical values. 

The specific formulation of the optimisation objective and constraints should reflect 
a purpose, in synchrony with regulations and policies. In other words, policies should
be amenable to be translated into optimisation models, and in the other direction, the result of 
optimisation models may suggest future regulations. In our case, for instance,
as in \cite{Garcia-Launay2018},  
we use a model well adapted to a regulation stating 
the weight $\alpha$ between objectives and optionally the relative weights $\beta_k$
of the impacts. Other strategies are:

\begin{itemize}
\item 

Converting several objectives to a common unit, e.g. to money.
If gas emissions and other pollutants can be evaluated in kg de CO$_2$-equivalent 
and this is turn in \euro\ per kg through taxes (or pollution trading), the problem 
boils down to a unique economic objective.
\item 
Establishing hard constraints on pollutants for each diet employed
\item 
Combining taxes and soft constraints, i.e. a ``cap and trade'' strategy, in 
which pollution is allowed for free up to a certain point, and then is still
allowed but a tax has to be paid on the excess. 
\end{itemize}

In any case, the optimisation setting allows policy makers to simulate 
and examine beforehand the 
consequences of dictating a policy (\cite{MoraesFadel2013}).

We have assumed that the whole herd of pigs arriving the same day is finished 
also the same day. This all-in-all-out rule
has been recommended for health reasons (see e.g. \cite{Scheidt1995}). 
Under this rule, it is still possible to ship some early-maturing pigs,
but the pens cannot be re-occupied until the whole herd is dispatched,
and the pens sanitised. The farm management has to evaluate the 
convenience of doing so, against the solution provided by our software.

We considered fixed prices at slaughterhouse; for fluctuations of prices, etc via Markov decision
processes, see \cite{Pourmoayed2022}.

We do not consider the possibility of 
partial availability of
ingredients can be considered, but can be easily taken into account
adding upper bounds to the composition of the diet.

Concerning the optimisation algorithm employed, the Nelder--Mead method, in one variant or another,
is the standard choice among deterministic algorithms for black-box optimisation.
They are usually applied in the context of continuous functions, but it works 
equally well with moderate bounded discontinuities, as it is the case here. 
Among the methods with a stochastic component, genetic algorithms, tabu search,
simulated annealing, and pure random search are equally appreciated; however
they tend to require many more function evaluations.

\subsection{On the growth model}

The growth model is a central piece of the whole methodology presented
in this paper. Its predictive success depends very much on the precision
of the estimated parameters, and this in turn 
depends on the quantity and quality of 
collected data. The parameters obtained for one genotype may be
useful for another genotype if they are close; but first-hand data 
will be much better.

\subsection{On the environmental impact}
The environmental impact of transport of feed have not been considered
here for simplicity, but it should be easy to include using a commercial database like 
GFLI (\cite{GFLI2024}) that takes into account origin and destiny of products.
In fact, an obvious way to reduce impacts is to reduce the distance
between producers and consumers whenever possible. Whether this
results in a decrease or an increase of the monetary cost can
be decided running the optimisation with a different set of 
ingredients in advance. Globalisation is the cause that the
cost may actually increase with local products (\cite{Andretta2021}).

It is also a simplification to assume that all environmental
impacts can be deduced from the feeding strategy.
Some impacts depend also on the particular diet formulation. For instance,
Nitrogen excretion in manure is known to be the case
(\cite{Andretta2021}).
This is a limitation of the use of pure linear (mixed integer) programming
as a subproblem to find least-cost diets once fixed the feedding strategy.

Manure need not necessarily treated as a negative output.
System expansion( \cite{Thomassen2008}), i.e. the 
use of manure to replace mineral fertilisers, can be considered
partially covered in our setting, simply by attaching a coefficient
zero, or even negative, to the impacts concerned.

\bibliographystyle{elsarticle-harv} 
{\small
\setlength{\bibsep}{3.0pt plus 1pt minus 1pt}
\bibliography{ReducePiPaper}

\begin{thebibliography}{70}
\expandafter\ifx\csname natexlab\endcsname\relax\def\natexlab#1{#1}\fi
\providecommand{\url}[1]{\texttt{#1}}
\providecommand{\href}[2]{#2}
\providecommand{\path}[1]{#1}
\providecommand{\DOIprefix}{doi:}
\providecommand{\ArXivprefix}{arXiv:}
\providecommand{\URLprefix}{URL: }
\providecommand{\Pubmedprefix}{pmid:}
\providecommand{\doi}[1]{\href{http://dx.doi.org/#1}{\path{#1}}}
\providecommand{\Pubmed}[1]{\href{pmid:#1}{\path{#1}}}
\providecommand{\bibinfo}[2]{#2}
\ifx\xfnm\relax \def\xfnm[#1]{\unskip,\space#1}\fi
\bibitem[{Alexander et~al.(2006)Alexander, Morel and
  Wood}]{AlexanderMorelWood2004}
\bibinfo{author}{Alexander, D.L.J.}, \bibinfo{author}{Morel, P.C.H.},
  \bibinfo{author}{Wood, G.R.}, \bibinfo{year}{2006}.
\newblock \bibinfo{title}{Feeding strategies for maximising gross margin in pig
  production}, in: \bibinfo{editor}{Pint{\'e}r, J.D.} (Ed.),
  \bibinfo{booktitle}{Global Optimization: Scientific and Engineering Case
  Studies}. \bibinfo{publisher}{Springer US}, \bibinfo{address}{Boston, MA},
  pp. \bibinfo{pages}{33--43}.
\newblock \DOIprefix\doi{10.1007/0-387-30927-6-2}.
\bibitem[{Andretta et~al.(2018)Andretta, Hauschild, Kipper, Pires and
  Pomar}]{Andretta2018}
\bibinfo{author}{Andretta, I.}, \bibinfo{author}{Hauschild, L.},
  \bibinfo{author}{Kipper, M.}, \bibinfo{author}{Pires, P.},
  \bibinfo{author}{Pomar, C.}, \bibinfo{year}{2018}.
\newblock \bibinfo{title}{Environmental impacts of precision feeding programs
  applied in pig production}.
\newblock \bibinfo{journal}{Animal} \bibinfo{volume}{12},
  \bibinfo{pages}{1990--1998}.
\newblock \DOIprefix\doi{10.1017/S1751731117003159}.
\bibitem[{Andretta et~al.(2021)Andretta, Hickmann, Remus, Franceschi, Mariani,
  Orso, Kipper, Létourneau-Montminy and Pomar}]{Andretta2021}
\bibinfo{author}{Andretta, I.}, \bibinfo{author}{Hickmann, F.M.W.},
  \bibinfo{author}{Remus, A.}, \bibinfo{author}{Franceschi, C.H.},
  \bibinfo{author}{Mariani, A.B.}, \bibinfo{author}{Orso, C.},
  \bibinfo{author}{Kipper, M.}, \bibinfo{author}{Létourneau-Montminy, M.P.},
  \bibinfo{author}{Pomar, C.}, \bibinfo{year}{2021}.
\newblock \bibinfo{title}{Environmental impacts of pig and poultry production:
  Insights from a systematic review}.
\newblock \bibinfo{journal}{Frontiers in Veterinary Science}
  \bibinfo{volume}{Volume 8 - 2021}.
\newblock \DOIprefix\doi{10.3389/fvets.2021.750733}.
\bibitem[{{AOAC International}(1984)}]{AOAC1984official}
\bibinfo{author}{{AOAC International}}, \bibinfo{year}{1984}.
\newblock \bibinfo{title}{Official Methods of Analysis}.
\newblock \bibinfo{edition}{14th} ed., \bibinfo{publisher}{Association of
  Official Analytical Chemists}, \bibinfo{address}{Arlington, VA}.
\bibitem[{Baldwin(1995)}]{Baldwin1995}
\bibinfo{author}{Baldwin, R.L.}, \bibinfo{year}{1995}.
\newblock \bibinfo{title}{Modeling Ruminant Digestion and Metabolism}.
\newblock \bibinfo{publisher}{CRC Press}, \bibinfo{address}{Boca Raton, FL}.
\bibitem[{Black and de~Lange(1995)}]{Black-deLange1995}
\bibinfo{author}{Black, J.}, \bibinfo{author}{de~Lange, C.},
  \bibinfo{year}{1995}.
\newblock \bibinfo{title}{Introduction to the principles of nutrient
  partitioning in the pig}, in: \bibinfo{editor}{Maughan, P.},
  \bibinfo{editor}{Verstegen, M.}, \bibinfo{editor}{Visser-Reyneveld, M.}
  (Eds.), \bibinfo{booktitle}{Modelling growth in the pig}.
  \bibinfo{publisher}{Purdue University Press}. number~\bibinfo{number}{78} in
  \bibinfo{series}{EAAP series}, pp. \bibinfo{pages}{33--44}.
\bibitem[{de~Blas-Beorlegui et~al.(2006)de~Blas-Beorlegui, González-Mateos and
  Gasa-Gasó}]{FEDNA2013}
\bibinfo{author}{de~Blas-Beorlegui, C.}, \bibinfo{author}{González-Mateos,
  G.}, \bibinfo{author}{Gasa-Gasó, J.}, \bibinfo{year}{2006}.
\newblock \bibinfo{title}{Necesidades nutricionales para ganado porcino, normas
  FEDNA}.
\newblock \bibinfo{publisher}{Fundación Española para el Desarrollo de la
  Nutrición Animal}.
\bibitem[{Bridges et~al.(1986)Bridges, Turner, Smith, Stahly and
  Loewer}]{Bridges1986}
\bibinfo{author}{Bridges, T.}, \bibinfo{author}{Turner, L.},
  \bibinfo{author}{Smith, E.}, \bibinfo{author}{Stahly, T.},
  \bibinfo{author}{Loewer, O.}, \bibinfo{year}{1986}.
\newblock \bibinfo{title}{A mathematical procedure for estimating animal growth
  and body composition}.
\newblock \bibinfo{journal}{Transactions of the ASAE} \bibinfo{volume}{29},
  \bibinfo{pages}{1342--1347}.
\bibitem[{Calderón~Díaz et~al.(2019)Calderón~Díaz, Shalloo, Niemi,
  Kyriazakis, McKeon, McCutcheon, Bohan and Manzanilla}]{TEAGASC2019}
\bibinfo{author}{Calderón~Díaz, J.A.}, \bibinfo{author}{Shalloo, L.},
  \bibinfo{author}{Niemi, J.K.}, \bibinfo{author}{Kyriazakis, I.},
  \bibinfo{author}{McKeon, M.}, \bibinfo{author}{McCutcheon, G.},
  \bibinfo{author}{Bohan, A.}, \bibinfo{author}{Manzanilla, E.G.},
  \bibinfo{year}{2019}.
\newblock \bibinfo{title}{Description, evaluation, and validation of the
  {T}eagasc {P}ig {P}roduction {M}odel}.
\newblock \bibinfo{journal}{Journal of Animal Science} \bibinfo{volume}{97},
  \bibinfo{pages}{2803--2821}.
\newblock \DOIprefix\doi{10.1093/jas/skz163}.
\bibitem[{Casellas et~al.(2024)Casellas, Salgado-López, Lorente, Diaz, Rathje,
  Gasa and Solà-Oriol}]{Casellas2024}
\bibinfo{author}{Casellas, J.}, \bibinfo{author}{Salgado-López, P.},
  \bibinfo{author}{Lorente, J.}, \bibinfo{author}{Diaz, I.S.},
  \bibinfo{author}{Rathje, T.}, \bibinfo{author}{Gasa, J.},
  \bibinfo{author}{Solà-Oriol, D.}, \bibinfo{year}{2024}.
\newblock \bibinfo{title}{Classification of light yorkshire pigs at different
  production stages using ordinary least squares and machine learning methods}.
\newblock \bibinfo{journal}{animal} \bibinfo{volume}{18},
  \bibinfo{pages}{101047}.
\newblock \DOIprefix\doi{https://doi.org/10.1016/j.animal.2023.101047}.
\bibitem[{Dumas et~al.(2008)Dumas, Dijkstra and France}]{Dumas2008}
\bibinfo{author}{Dumas, A.}, \bibinfo{author}{Dijkstra, J.},
  \bibinfo{author}{France, J.}, \bibinfo{year}{2008}.
\newblock \bibinfo{title}{Mathematical modelling in animal nutrition: a
  centenary review}.
\newblock \bibinfo{journal}{The Journal of Agricultural Sciences}
  \bibinfo{volume}{146}, \bibinfo{pages}{123–142}.
\newblock \DOIprefix\doi{10.1017/S0021859608007703}.
\bibitem[{Ellis et~al.(2020)Ellis, Jacobs, Dijkstra, van Laar, Cant, Tulpan and
  Ferguson}]{EllisJacobs2020}
\bibinfo{author}{Ellis, J.L.}, \bibinfo{author}{Jacobs, M.},
  \bibinfo{author}{Dijkstra, J.}, \bibinfo{author}{van Laar, H.},
  \bibinfo{author}{Cant, J.P.}, \bibinfo{author}{Tulpan, D.},
  \bibinfo{author}{Ferguson, N.}, \bibinfo{year}{2020}.
\newblock \bibinfo{title}{Review: Synergy between mechanistic modelling and
  data-driven models for modern animal production systems in the era of big
  data}.
\newblock \bibinfo{journal}{animal} \bibinfo{volume}{14},
  \bibinfo{pages}{s223–s237}.
\newblock \DOIprefix\doi{10.1017/S1751731120000312}.
\bibitem[{Fetting(2020)}]{Fetting2020}
\bibinfo{author}{Fetting, C.}, \bibinfo{year}{2020}.
\newblock \bibinfo{title}{The European Green Deal}.
\newblock \bibinfo{type}{Report}. European Sustainable Development Network
  (ESDN). \bibinfo{address}{ESDN Office, Vienna}.
\bibitem[{Finkbeiner et~al.(2014)Finkbeiner, Ackermann, Bach, Berger,
  Brankatschk, Chang, Grinberg, Lehmann, Mart{\'i}nez-Blanco, Minkov,
  Neugebauer, Scheumann, Schneider and Wolf}]{Finkbeiner2014}
\bibinfo{author}{Finkbeiner, M.}, \bibinfo{author}{Ackermann, R.},
  \bibinfo{author}{Bach, V.}, \bibinfo{author}{Berger, M.},
  \bibinfo{author}{Brankatschk, G.}, \bibinfo{author}{Chang, Y.J.},
  \bibinfo{author}{Grinberg, M.}, \bibinfo{author}{Lehmann, A.},
  \bibinfo{author}{Mart{\'i}nez-Blanco, J.}, \bibinfo{author}{Minkov, N.},
  \bibinfo{author}{Neugebauer, S.}, \bibinfo{author}{Scheumann, R.},
  \bibinfo{author}{Schneider, L.}, \bibinfo{author}{Wolf, K.},
  \bibinfo{year}{2014}.
\newblock \bibinfo{title}{Challenges in life cycle assessment: An overview of
  current gaps and research needs}, in: \bibinfo{editor}{Kl{\"o}pffer, W.}
  (Ed.), \bibinfo{booktitle}{Background and Future Prospects in Life Cycle
  Assessment}. \bibinfo{publisher}{Springer Netherlands},
  \bibinfo{address}{Dordrecht}, pp. \bibinfo{pages}{207--258}.
\newblock \DOIprefix\doi{10.1007/978-94-017-8697-3-7}.
\bibitem[{Fuller and Wang(1990)}]{Fuller1990}
\bibinfo{author}{Fuller, M.F.}, \bibinfo{author}{Wang, T.C.},
  \bibinfo{year}{1990}.
\newblock \bibinfo{title}{Digestible ideal protein -- a concept for protein and
  amino acid requirements of pigs}.
\newblock \bibinfo{journal}{Proceedings of the Nutrition Society}
  \bibinfo{volume}{49}, \bibinfo{pages}{113--120}.
\newblock \DOIprefix\doi{10.1079/PNS19900016}.
\bibitem[{Galassi et~al.(2021)Galassi, Davies, Theiler, Gough, Jungman, Alken,
  Booth, Rossi and Ulerich}]{Galassi2021}
\bibinfo{author}{Galassi, M.}, \bibinfo{author}{Davies, J.},
  \bibinfo{author}{Theiler, J.}, \bibinfo{author}{Gough, B.},
  \bibinfo{author}{Jungman, G.}, \bibinfo{author}{Alken, P.},
  \bibinfo{author}{Booth, M.}, \bibinfo{author}{Rossi, F.},
  \bibinfo{author}{Ulerich, U.}, \bibinfo{year}{2021}.
\newblock \bibinfo{title}{GNU Scientific Library reference manual}.
\newblock \URLprefix \url{https://www.gnu.org/software/gsl}.
\bibitem[{Garcia-Launay et~al.(2018)Garcia-Launay, Dusart, Espagnol,
  Laisse-Redoux, Gaudré, Méda and Wilfart}]{Garcia-Launay2018}
\bibinfo{author}{Garcia-Launay, F.}, \bibinfo{author}{Dusart, L.},
  \bibinfo{author}{Espagnol, S.}, \bibinfo{author}{Laisse-Redoux, S.},
  \bibinfo{author}{Gaudré, D.}, \bibinfo{author}{Méda, B.},
  \bibinfo{author}{Wilfart, A.}, \bibinfo{year}{2018}.
\newblock \bibinfo{title}{Multiobjective formulation is an effective method to
  reduce environmental impacts of livestock feeds}.
\newblock \bibinfo{journal}{British Journal of Nutrition}
  \bibinfo{volume}{120}, \bibinfo{pages}{1298–1309}.
\newblock \DOIprefix\doi{10.1017/S0007114518002672}.
\bibitem[{{Global Feed LCA Institute}(2024)}]{GFLI2024}
\bibinfo{author}{{Global Feed LCA Institute}}, \bibinfo{year}{2024}.
\newblock \bibinfo{title}{{GFLI Database (Version 2.2)}}.
\newblock \bibinfo{howpublished}{\url{https://globalfeedlca.org}}.
\newblock \bibinfo{note}{Accessed: 2026-06-17}.
\bibitem[{Halas et~al.(2004)Halas, Dijkstra, Babinszky, Verstegen and
  Gerrits}]{Halas2004}
\bibinfo{author}{Halas, V.}, \bibinfo{author}{Dijkstra, J.},
  \bibinfo{author}{Babinszky, L.}, \bibinfo{author}{Verstegen, M.W.A.},
  \bibinfo{author}{Gerrits, W.J.J.}, \bibinfo{year}{2004}.
\newblock \bibinfo{title}{Modelling of nutrient partitioning in growing pigs to
  predict their anatomical body composition. 1. model description}.
\newblock \bibinfo{journal}{British Journal of Nutrition} \bibinfo{volume}{92},
  \bibinfo{pages}{707--723}.
\bibitem[{Hauschild et~al.(2012)Hauschild, Lovatto, Pomar and
  Pomar}]{HauschildLovattoPomar2012}
\bibinfo{author}{Hauschild, L.}, \bibinfo{author}{Lovatto, P.A.},
  \bibinfo{author}{Pomar, J.}, \bibinfo{author}{Pomar, C.},
  \bibinfo{year}{2012}.
\newblock \bibinfo{title}{Development of sustainable precision farming systems
  for swine: Estimating real-time individual amino acid requirements in
  growing-finishing pigs}.
\newblock \bibinfo{journal}{Journal of Animal Science} \bibinfo{volume}{90},
  \bibinfo{pages}{2255--2263}.
\newblock \DOIprefix\doi{10.2527/jas.2011-4252}.
\bibitem[{Hauschild et~al.(2010)Hauschild, Pomar and
  Lovatto}]{HauschildPomarLovatto2010}
\bibinfo{author}{Hauschild, L.}, \bibinfo{author}{Pomar, C.},
  \bibinfo{author}{Lovatto, P.A.}, \bibinfo{year}{2010}.
\newblock \bibinfo{title}{Systematic comparison of the empirical and factorial
  methods used to estimate the nutrient requirements of growing pigs}.
\newblock \bibinfo{journal}{animal} \bibinfo{volume}{4},
  \bibinfo{pages}{714–723}.
\newblock \DOIprefix\doi{10.1017/S1751731109991546}.
\bibitem[{Huijbregts et~al.(2003)Huijbregts, Breedveld, Huppes, {de Koning},
  {van Oers} and Suh}]{Huijbregts2003}
\bibinfo{author}{Huijbregts, M.}, \bibinfo{author}{Breedveld, L.},
  \bibinfo{author}{Huppes, G.}, \bibinfo{author}{{de Koning}, A.},
  \bibinfo{author}{{van Oers}, L.}, \bibinfo{author}{Suh, S.},
  \bibinfo{year}{2003}.
\newblock \bibinfo{title}{Normalisation figures for environmental life-cycle
  assessment: The netherlands (1997/1998), western europe (1995) and the world
  (1990 and 1995)}.
\newblock \bibinfo{journal}{Journal of Cleaner Production}
  \bibinfo{volume}{11}, \bibinfo{pages}{737--748}.
\newblock \DOIprefix\doi{10.1016/S0959-6526(02)00132-4}.
\bibitem[{Jacobs et~al.(2022)Jacobs, Remus, Gaillard, Menendez, Tedeschi,
  Neethirajan and Ellis}]{Jacobs-Remus2022}
\bibinfo{author}{Jacobs, M.}, \bibinfo{author}{Remus, A.},
  \bibinfo{author}{Gaillard, C.}, \bibinfo{author}{Menendez, Hector~M, I.},
  \bibinfo{author}{Tedeschi, L.O.}, \bibinfo{author}{Neethirajan, S.},
  \bibinfo{author}{Ellis, J.L.}, \bibinfo{year}{2022}.
\newblock \bibinfo{title}{Asas-nanp symposium: Mathematical modeling in animal
  nutrition: Limitations and potential next steps for modeling and modelers in
  the animal sciences}.
\newblock \bibinfo{journal}{Journal of Animal Science} \bibinfo{volume}{100},
  \bibinfo{pages}{skac132}.
\newblock \DOIprefix\doi{10.1093/jas/skac132}.
\bibitem[{de~Lange(1995)}]{deLange1995}
\bibinfo{author}{de~Lange, C.}, \bibinfo{year}{1995}.
\newblock \bibinfo{title}{Framework for a simplified model to demonstrate
  principles of nutrient paretitioning for growth in the pig}, in:
  \bibinfo{editor}{Maughan, P.}, \bibinfo{editor}{Verstegen, M.},
  \bibinfo{editor}{Visser-Reyneveld, M.} (Eds.), \bibinfo{booktitle}{Modelling
  growth in the pig}. \bibinfo{publisher}{Wageningen Academic}, pp.
  \bibinfo{pages}{71--85}.
\newblock \DOIprefix\doi{10.1163/9789004684287\_018}.
\bibitem[{de~Lange et~al.(2001)de~Lange, Marty, Birkett, Morel and
  Szkotnicki}]{deLangeMarty2001}
\bibinfo{author}{de~Lange, C.}, \bibinfo{author}{Marty, B.},
  \bibinfo{author}{Birkett, S.}, \bibinfo{author}{Morel, P.},
  \bibinfo{author}{Szkotnicki, B.}, \bibinfo{year}{2001}.
\newblock \bibinfo{title}{Application of pig growth models in commercial pork
  production}.
\newblock \bibinfo{journal}{Canadian Journal of Animal Science}
  \bibinfo{volume}{81}, \bibinfo{pages}{1--8}.
\newblock \DOIprefix\doi{10.4141/A00-006}.
\bibitem[{de~Lange et~al.(1999)de~Lange, Nyachoti and
  Birkett}]{deLangeNyachotiBirkett1999}
\bibinfo{author}{de~Lange, C.}, \bibinfo{author}{Nyachoti, M.},
  \bibinfo{author}{Birkett, S.}, \bibinfo{year}{1999}.
\newblock \bibinfo{title}{Manipulation of diets to minimize the contribution to
  environmental pollution}.
\newblock \bibinfo{journal}{Adavances in Pork Production} \bibinfo{volume}{10},
  \bibinfo{pages}{173--186}.
\bibitem[{de~Lange et~al.(2003)de~Lange, Morel and
  Birkett}]{deLangeMorelBirkett2003}
\bibinfo{author}{de~Lange, C.F.M.}, \bibinfo{author}{Morel, P.C.H.},
  \bibinfo{author}{Birkett, S.H.}, \bibinfo{year}{2003}.
\newblock \bibinfo{title}{Modeling chemical and physical body composition of
  the growing pig}.
\newblock \bibinfo{journal}{Journal of Animal Science} \bibinfo{volume}{81},
  \bibinfo{pages}{E159--E165}.
\newblock \DOIprefix\doi{10.2527/2003.8114\_suppl\_2E159x}.
\bibitem[{Lassaletta et~al.(2019)Lassaletta, Estellés, Beusen, Bouwman,
  Calvet, {van Grinsven}, Doelman, Stehfest, Uwizeye and
  Westhoek}]{Lassaletta2019}
\bibinfo{author}{Lassaletta, L.}, \bibinfo{author}{Estellés, F.},
  \bibinfo{author}{Beusen, A.H.}, \bibinfo{author}{Bouwman, L.},
  \bibinfo{author}{Calvet, S.}, \bibinfo{author}{{van Grinsven}, H.J.},
  \bibinfo{author}{Doelman, J.C.}, \bibinfo{author}{Stehfest, E.},
  \bibinfo{author}{Uwizeye, A.}, \bibinfo{author}{Westhoek, H.},
  \bibinfo{year}{2019}.
\newblock \bibinfo{title}{Future global pig production systems according to the
  shared socioeconomic pathways}.
\newblock \bibinfo{journal}{Science of The Total Environment}
  \bibinfo{volume}{665}, \bibinfo{pages}{739--751}.
\newblock \DOIprefix\doi{https://doi.org/10.1016/j.scitotenv.2019.02.079}.
\bibitem[{Luersen et~al.(2004)Luersen, Le~Riche and
  Guyon}]{LuersenLeRicheGuyon2004}
\bibinfo{author}{Luersen, M.A.}, \bibinfo{author}{Le~Riche, R.},
  \bibinfo{author}{Guyon, F.}, \bibinfo{year}{2004}.
\newblock \bibinfo{title}{A constrained, globalized, and bounded nelder--mead
  method for engineering optimization}.
\newblock \bibinfo{journal}{Structural and Multidisciplinary Optimization}
  \bibinfo{volume}{27}, \bibinfo{pages}{43--54}.
\newblock \DOIprefix\doi{10.1007/s00158-003-0320-9}.
\bibitem[{Mackenzie et~al.(2016)Mackenzie, Leinonen, Ferguson and
  Kyriazakis}]{Mackenzie2016}
\bibinfo{author}{Mackenzie, S.G.}, \bibinfo{author}{Leinonen, I.},
  \bibinfo{author}{Ferguson, N.}, \bibinfo{author}{Kyriazakis, I.},
  \bibinfo{year}{2016}.
\newblock \bibinfo{title}{Towards a methodology to formulate sustainable diets
  for livestock: accounting for environmental impact in diet formulation}.
\newblock \bibinfo{journal}{British Journal of Nutrition}
  \bibinfo{volume}{115}, \bibinfo{pages}{1860–1874}.
\newblock \DOIprefix\doi{10.1017/S0007114516000763}.
\bibitem[{McAuliffe et~al.(2016)McAuliffe, Chapman and Sage}]{McAuliffe2016}
\bibinfo{author}{McAuliffe, G.A.}, \bibinfo{author}{Chapman, D.V.},
  \bibinfo{author}{Sage, C.L.}, \bibinfo{year}{2016}.
\newblock \bibinfo{title}{A thematic review of life cycle assessment (lca)
  applied to pig production}.
\newblock \bibinfo{journal}{Environmental Impact Assessment Review}
  \bibinfo{volume}{56}, \bibinfo{pages}{12--22}.
\newblock \DOIprefix\doi{https://doi.org/10.1016/j.eiar.2015.08.008}.
\bibitem[{van Milgen et~al.(1998)van Milgen, Bernier, Lecozler, Dubois and
  Noblet}]{vanMilgen1998}
\bibinfo{author}{van Milgen, J.}, \bibinfo{author}{Bernier, J.F.},
  \bibinfo{author}{Lecozler, Y.}, \bibinfo{author}{Dubois, S.},
  \bibinfo{author}{Noblet, J.}, \bibinfo{year}{1998}.
\newblock \bibinfo{title}{Major determinants of fasting heat production and
  energetic cost of activity in growing pigs of different body weight and
  breed/castration combination}.
\newblock \bibinfo{journal}{British Journal of Nutrition} \bibinfo{volume}{79},
  \bibinfo{pages}{509–517}.
\newblock \DOIprefix\doi{10.1079/BJN19980089}.
\bibitem[{van Milgen and Dourmad(2015)}]{vanMilgen2015}
\bibinfo{author}{van Milgen, J.}, \bibinfo{author}{Dourmad, J.Y.},
  \bibinfo{year}{2015}.
\newblock \bibinfo{title}{Concept and application of ideal protein for pigs}.
\newblock \bibinfo{journal}{Journal of Animal Science and Biotechnology}
  \bibinfo{volume}{6}, \bibinfo{pages}{15}.
\newblock \URLprefix \url{https://doi.org/10.1186/s40104-015-0016-1},
  \DOIprefix\doi{10.1186/s40104-015-0016-1}.
\bibitem[{van Milgen and Noblet(1999)}]{vanMilgenNoblet1999}
\bibinfo{author}{van Milgen, J.}, \bibinfo{author}{Noblet, J.},
  \bibinfo{year}{1999}.
\newblock \bibinfo{title}{Energy partitioning in growing pigs: the use of a
  multivariate model as an alternative for the factorial analysis}.
\newblock \bibinfo{journal}{Journal of Animal Science} \bibinfo{volume}{77},
  \bibinfo{pages}{2154--2162}.
\newblock \DOIprefix\doi{10.2527/1999.7782154x}.
\bibitem[{van Milgen et~al.(2000)van Milgen, Quiniou and
  Noblet}]{vanMilgenQuiniouNoblet2000}
\bibinfo{author}{van Milgen, J.}, \bibinfo{author}{Quiniou, N.},
  \bibinfo{author}{Noblet, J.}, \bibinfo{year}{2000}.
\newblock \bibinfo{title}{Modelling the relation between energy intake and
  protein and lipid deposition in growing pigs}.
\newblock \bibinfo{journal}{Animal Science} \bibinfo{volume}{71},
  \bibinfo{pages}{119–130}.
\newblock \DOIprefix\doi{10.1017/S1357729800054941}.
\bibitem[{van Milgen et~al.(2008)van Milgen, Valancogne, Dubois, Dourmad, Sève
  and Noblet}]{vanMilgen2008}
\bibinfo{author}{van Milgen, J.}, \bibinfo{author}{Valancogne, A.},
  \bibinfo{author}{Dubois, S.}, \bibinfo{author}{Dourmad, J.Y.},
  \bibinfo{author}{Sève, B.}, \bibinfo{author}{Noblet, J.},
  \bibinfo{year}{2008}.
\newblock \bibinfo{title}{Inraporc: A model and decision support tool for the
  nutrition of growing pigs}.
\newblock \bibinfo{journal}{Animal Feed Science and Technology}
  \bibinfo{volume}{143}, \bibinfo{pages}{387--405}.
\newblock \DOIprefix\doi{10.1016/j.anifeedsci.2007.05.020}.
\bibitem[{Moraes and Fadel(2013)}]{MoraesFadel2013}
\bibinfo{author}{Moraes, L.E.}, \bibinfo{author}{Fadel, J.G.},
  \bibinfo{year}{2013}.
\newblock \bibinfo{title}{Minimizing environmental impacts of livestock
  production using diet optimization models.}, in:
  \bibinfo{booktitle}{Sustainable Animal Agriculture}, pp.
  \bibinfo{pages}{67--82}.
\newblock \DOIprefix\doi{10.1079/9781780640426.0067}.
\bibitem[{Morel et~al.(2010)Morel, Alexander, Sherriff, Sirisatien and
  Wood}]{MorelSirisatien2010}
\bibinfo{author}{Morel, P.}, \bibinfo{author}{Alexander, D.},
  \bibinfo{author}{Sherriff, R.}, \bibinfo{author}{Sirisatien, D.},
  \bibinfo{author}{Wood, G.}, \bibinfo{year}{2010}.
\newblock \bibinfo{title}{A new development in pig growth modelling}, in:
  \bibinfo{editor}{Sauvant, D.}, \bibinfo{editor}{van Milgen, J.},
  \bibinfo{editor}{Faverdin, P.}, \bibinfo{editor}{Friggens, N.} (Eds.),
  \bibinfo{booktitle}{Modelling Nutrient Digestion and Utilisation in Farm
  Animals}. \bibinfo{publisher}{Wageningen Academic Publishers}, pp.
  \bibinfo{pages}{83--90}.
\bibitem[{Morel et~al.(2011)Morel, Alexander, Sherriff, Sirisatien and
  Wood}]{Morel-Sirisatien2011}
\bibinfo{author}{Morel, P.}, \bibinfo{author}{Alexander, D.},
  \bibinfo{author}{Sherriff, R.}, \bibinfo{author}{Sirisatien, D.},
  \bibinfo{author}{Wood, G.}, \bibinfo{year}{2011}.
\newblock \bibinfo{title}{A new development in pig growth modelling}, in:
  \bibinfo{editor}{Sauvant, D.}, \bibinfo{editor}{Van~Milgen, J.},
  \bibinfo{editor}{Faverdin, P.}, \bibinfo{editor}{Friggens, N.} (Eds.),
  \bibinfo{booktitle}{Modelling nutrient digestion and utilisation in farm
  animals}. \bibinfo{publisher}{Wageningen Academic Publishers}, pp.
  \bibinfo{pages}{83--90}.
\newblock \DOIprefix\doi{10.3920/978-90-8686-712-7-9}.
\bibitem[{Morel and Hill(2013)}]{MorelHill2013}
\bibinfo{author}{Morel, P.}, \bibinfo{author}{Hill, J.}, \bibinfo{year}{2013}.
\newblock \bibinfo{title}{Feeding strategies to minimize environmental impact
  of growing pigs}, in: \bibinfo{editor}{Hassouna, M.},
  \bibinfo{editor}{Guingand, N.} (Eds.), \bibinfo{booktitle}{Emili 2012 :
  Emissions of gas and dust from livestock : [proceedings of the International
  Syposium of Emissions of Gas and Dust from Livestock, Saint-Malo, France,
  June 10-13, 2012]}. \bibinfo{publisher}{Institut National de la Recherche
  Agronomique}, \bibinfo{address}{Paris}, pp. \bibinfo{pages}{265--268}.
\bibitem[{Morel et~al.(2012)Morel, Sirisatien and
  Wood}]{MorelSirisatienWood2012}
\bibinfo{author}{Morel, P.}, \bibinfo{author}{Sirisatien, D.},
  \bibinfo{author}{Wood, G.}, \bibinfo{year}{2012}.
\newblock \bibinfo{title}{Effect of pig type, costs and prices, and dietary
  restraints on dietary nutrient specification for maximum profitability in
  grower-finisher pig herds: A theoretical approach}.
\newblock \bibinfo{journal}{Livestock Science} \bibinfo{volume}{148},
  \bibinfo{pages}{255--267}.
\newblock \DOIprefix\doi{10.1016/j.livsci.2012.06.015}.
\bibitem[{Morel and Wood(2005)}]{MorelWood2005}
\bibinfo{author}{Morel, P.}, \bibinfo{author}{Wood, G.}, \bibinfo{year}{2005}.
\newblock \bibinfo{title}{Optimisation of nutrient use to maximise
  profitability and minimise nitrogen excretion in pig meat productions
  systems}.
\newblock \bibinfo{journal}{ISHS Acta Horticulturae} \bibinfo{volume}{674},
  \bibinfo{pages}{269--275}.
\bibitem[{Morel et~al.(2008)Morel, Wood and
  Sirisatien}]{MorelWoodSirisatien2008}
\bibinfo{author}{Morel, P.C.H.}, \bibinfo{author}{Wood, G.R.},
  \bibinfo{author}{Sirisatien, D.}, \bibinfo{year}{2008}.
\newblock \bibinfo{title}{Effect of genotype, population size and genotype
  variation on optimal diet determination for growing pigs}.
\newblock \bibinfo{journal}{ISHS Acta Horticulturae} ,
  \bibinfo{pages}{287--292}\DOIprefix\doi{10.17660/ActaHortic.2008.802.37}.
\bibitem[{Moughan and Verstegen(1988)}]{Moughan-Verstegen1988}
\bibinfo{author}{Moughan, P.}, \bibinfo{author}{Verstegen, M.},
  \bibinfo{year}{1988}.
\newblock \bibinfo{title}{The modelling of growth in the pig}.
\newblock \bibinfo{journal}{Netherlands Journal of Agricultural Science}
  \bibinfo{volume}{36}, \bibinfo{pages}{145--166}.
\bibitem[{Méda et~al.(2021)Méda, Garcia-Launay, Dusart, Ponchant, Espagnol
  and Wilfart}]{Meda2021}
\bibinfo{author}{Méda, B.}, \bibinfo{author}{Garcia-Launay, F.},
  \bibinfo{author}{Dusart, L.}, \bibinfo{author}{Ponchant, P.},
  \bibinfo{author}{Espagnol, S.}, \bibinfo{author}{Wilfart, A.},
  \bibinfo{year}{2021}.
\newblock \bibinfo{title}{Reducing environmental impacts of feed using
  multiobjective formulation: What benefits at the farm gate for pig and
  broiler production?}
\newblock \bibinfo{journal}{Animal} \bibinfo{volume}{15},
  \bibinfo{pages}{100024}.
\newblock \DOIprefix\doi{10.1016/j.animal.2020.100024}.
\bibitem[{Nelder and Mead(1965)}]{NelderMead1965}
\bibinfo{author}{Nelder, J.A.}, \bibinfo{author}{Mead, R.},
  \bibinfo{year}{1965}.
\newblock \bibinfo{title}{A simplex method for function minimization}.
\newblock \bibinfo{journal}{The Computer Journal} \bibinfo{volume}{7},
  \bibinfo{pages}{308--313}.
\newblock \DOIprefix\doi{10.1093/comjnl/7.4.308}.
\bibitem[{Noblet et~al.(1994)Noblet, Fortune, Shi and Dubois}]{Noblet1994}
\bibinfo{author}{Noblet, J.}, \bibinfo{author}{Fortune, H.},
  \bibinfo{author}{Shi, X.S.}, \bibinfo{author}{Dubois, S.},
  \bibinfo{year}{1994}.
\newblock \bibinfo{title}{Prediction of net energy value of feeds for growing
  pigs}.
\newblock \bibinfo{journal}{Journal of Animal Science} \bibinfo{volume}{72},
  \bibinfo{pages}{344--354}.
\newblock \DOIprefix\doi{10.2527/1994.722344x}.
\bibitem[{Noblet and van Milgen(2004)}]{Noblet2004}
\bibinfo{author}{Noblet, J.}, \bibinfo{author}{van Milgen, J.},
  \bibinfo{year}{2004}.
\newblock \bibinfo{title}{Energy value of pig feeds: Effect of pig body weight
  and energy evaluation system}.
\newblock \bibinfo{journal}{Journal of Animal Science} \bibinfo{volume}{82},
  \bibinfo{pages}{E229--E238}.
\newblock \DOIprefix\doi{10.2527/2004.82\_supplE.E229x}.
\bibitem[{Nocedal and Wright(2006)}]{NocedalWright2006}
\bibinfo{author}{Nocedal, J.}, \bibinfo{author}{Wright, S.J.},
  \bibinfo{year}{2006}.
\newblock \bibinfo{title}{{Numerical Optimization}}.
\newblock Springer Series in Operations Research and Financial Engineering.
  \bibinfo{edition}{2} ed., \bibinfo{publisher}{Springer},
  \bibinfo{address}{New York}.
\newblock \DOIprefix\doi{10.1007/978-0-387-40065-5}.
\bibitem[{NRC(2012)}]{NRC2012}
\bibinfo{author}{NRC}, \bibinfo{year}{2012}.
\newblock \bibinfo{title}{Nutrient Requirements of Swine: Eleventh Revised
  Edition}.
\newblock \bibinfo{publisher}{The National Academies Press},
  \bibinfo{address}{Washington, DC}.
\newblock \DOIprefix\doi{10.17226/13298}.
\bibitem[{OECD/FAO(2024)}]{OECD-FAO2024}
\bibinfo{author}{OECD/FAO}, \bibinfo{year}{2024}.
\newblock \bibinfo{title}{OECD-FAO Agricultural Outlook 2024-2033}.
\newblock \DOIprefix\doi{10.1787/4c5d2cfb-en}.
\bibitem[{Pomar et~al.(2007)Pomar, Dubeau, Létourneau-Montminy, Boucher and
  Julien}]{PomarDubeau2007}
\bibinfo{author}{Pomar, C.}, \bibinfo{author}{Dubeau, F.},
  \bibinfo{author}{Létourneau-Montminy, M.P.}, \bibinfo{author}{Boucher, C.},
  \bibinfo{author}{Julien, P.O.}, \bibinfo{year}{2007}.
\newblock \bibinfo{title}{Reducing phosphorus concentration in pig diets by
  adding an environmental objective to the traditional feed formulation
  algorithm}.
\newblock \bibinfo{journal}{Livestock Science} \bibinfo{volume}{111},
  \bibinfo{pages}{16--27}.
\newblock \DOIprefix\doi{https://doi.org/10.1016/j.livsci.2006.11.011}.
\bibitem[{Pomar et~al.(2003)Pomar, Kyriazakis, Emmans and Knap}]{Pomar2003}
\bibinfo{author}{Pomar, C.}, \bibinfo{author}{Kyriazakis, I.},
  \bibinfo{author}{Emmans, G.C.}, \bibinfo{author}{Knap, P.W.},
  \bibinfo{year}{2003}.
\newblock \bibinfo{title}{Modeling stochasticity: Dealing with populations
  rather than individual pigs}.
\newblock \bibinfo{journal}{Journal of Animal Science} \bibinfo{volume}{81},
  \bibinfo{pages}{E178--E186}.
\newblock \DOIprefix\doi{10.2527/2003.8114\_suppl\_2E178x}.
\bibitem[{Pomar et~al.(2019)Pomar, van Milgen and Remus}]{Pomar2019}
\bibinfo{author}{Pomar, C.}, \bibinfo{author}{van Milgen, J.},
  \bibinfo{author}{Remus, A.}, \bibinfo{year}{2019}.
\newblock \bibinfo{title}{Precision livestock feeding, principle and practice},
  in: \bibinfo{booktitle}{Poultry and Pig Nutrition}.
  \bibinfo{publisher}{Wageningen Academic}, pp. \bibinfo{pages}{397--418}.
\newblock \DOIprefix\doi{10.3920/978-90-8686-884-1-18}.
\bibitem[{Pourmoayed and Nielsen(2022)}]{Pourmoayed2022}
\bibinfo{author}{Pourmoayed, R.}, \bibinfo{author}{Nielsen, L.R.},
  \bibinfo{year}{2022}.
\newblock \bibinfo{title}{Optimizing pig marketing decisions under price
  fluctuations}.
\newblock \bibinfo{journal}{Annals of Operations Research}
  \bibinfo{volume}{314}, \bibinfo{pages}{617--644}.
\newblock \DOIprefix\doi{10.1007/s10479-020-03646-0}.
\bibitem[{Quiniou et~al.(1995)Quiniou, Noblet, Milgen and
  Dourmad}]{Quiniou1995}
\bibinfo{author}{Quiniou, N.}, \bibinfo{author}{Noblet, J.},
  \bibinfo{author}{Milgen, J.}, \bibinfo{author}{Dourmad, J.Y.},
  \bibinfo{year}{1995}.
\newblock \bibinfo{title}{Effect of energy intake on performance, nutrient and
  tissue gain and protein and energy utilization in growing boars}.
\newblock \bibinfo{journal}{Animal Science} \bibinfo{volume}{61},
  \bibinfo{pages}{133 -- 143}.
\newblock \DOIprefix\doi{10.1017/S1357729800013618}.
\bibitem[{Remus et~al.(2020)Remus, Hauschild, Methot and Pomar}]{Remus2020}
\bibinfo{author}{Remus, A.}, \bibinfo{author}{Hauschild, L.},
  \bibinfo{author}{Methot, S.}, \bibinfo{author}{Pomar, C.},
  \bibinfo{year}{2020}.
\newblock \bibinfo{title}{Precision livestock farming: real-time estimation of
  daily protein deposition in growing–finishing pigs}.
\newblock \bibinfo{journal}{Animal} \bibinfo{volume}{14},
  \bibinfo{pages}{s360--s370}.
\newblock \DOIprefix\doi{10.1017/S1751731120001469}.
\bibitem[{Ruiz-Ascacibar et~al.(2019)Ruiz-Ascacibar, Stoll, Bee and
  Schlegel}]{RuizAscacibar2019}
\bibinfo{author}{Ruiz-Ascacibar, I.}, \bibinfo{author}{Stoll, P.},
  \bibinfo{author}{Bee, G.}, \bibinfo{author}{Schlegel, P.},
  \bibinfo{year}{2019}.
\newblock \bibinfo{title}{Dynamics of the mineral composition and deposition
  rates in the empty body of entire males, castrates and female pigs}.
\newblock \bibinfo{journal}{Animal} \bibinfo{volume}{13},
  \bibinfo{pages}{950--958}.
\newblock \DOIprefix\doi{https://doi.org/10.1017/S1751731118002495}.
\bibitem[{Salgado-López et~al.(2024)Salgado-López, Casellas, Solar~Diaz,
  Rathje, Gasa and Solà-Oriol}]{Salgado2024}
\bibinfo{author}{Salgado-López, P.}, \bibinfo{author}{Casellas, J.},
  \bibinfo{author}{Solar~Diaz, I.}, \bibinfo{author}{Rathje, T.},
  \bibinfo{author}{Gasa, J.}, \bibinfo{author}{Solà-Oriol, D.},
  \bibinfo{year}{2024}.
\newblock \bibinfo{title}{Applicability of machine learning methods for
  classifying lightweight pigs in commercial conditions}.
\newblock \bibinfo{journal}{Translational Animal Science} \bibinfo{volume}{8},
  \bibinfo{pages}{txae171}.
\newblock \DOIprefix\doi{10.1093/tas/txae171}.
\bibitem[{Scheidt et~al.(1995)Scheidt, Cline, Clark, Mayrose, Alstine, Diekman
  and Singleton}]{Scheidt1995}
\bibinfo{author}{Scheidt, A.B.}, \bibinfo{author}{Cline, T.R.},
  \bibinfo{author}{Clark, L.K.}, \bibinfo{author}{Mayrose, V.B.},
  \bibinfo{author}{Alstine, W.G.V.}, \bibinfo{author}{Diekman, M.A.},
  \bibinfo{author}{Singleton, W.L.}, \bibinfo{year}{1995}.
\newblock \bibinfo{title}{The effect of all-in-all-out growing-finishing on the
  health of pigs}.
\newblock \bibinfo{journal}{Journal of Swine Health and Production}
  \bibinfo{volume}{3}, \bibinfo{pages}{202--205}.
\bibitem[{Sirisatien(2011)}]{SirisatienThesis2011}
\bibinfo{author}{Sirisatien, D.}, \bibinfo{year}{2011}.
\newblock \bibinfo{title}{Optimal Animal Nutrition}.
\newblock \bibinfo{type}{Phd thesis}. MacQuarie University.
\bibitem[{Sirisatien et~al.(2009)Sirisatien, Wood, Dong and
  Morel}]{Sirisatien2009}
\bibinfo{author}{Sirisatien, D.}, \bibinfo{author}{Wood, G.R.},
  \bibinfo{author}{Dong, M.}, \bibinfo{author}{Morel, P.C.H.},
  \bibinfo{year}{2009}.
\newblock \bibinfo{title}{Two aspects of optimal diet determination for pig
  production: efficiency of solution and incorporation of cost variation}.
\newblock \bibinfo{journal}{Journal of Global Optimization}
  \bibinfo{volume}{43}, \bibinfo{pages}{249--261}.
\newblock \DOIprefix\doi{10.1007/s10898-007-9262-x}.
\bibitem[{Sirisatien et~al.(2005)Sirisatien, Morel and
  Siriwathananukul}]{SirisatienWood2005}
\bibinfo{author}{Sirisatien, Suangdaw amd~Wood, G.}, \bibinfo{author}{Morel,
  P.}, \bibinfo{author}{Siriwathananukul, Y.}, \bibinfo{year}{2005}.
\newblock \bibinfo{title}{Designing an optimal pig feeding schedule in
  {S}outhern {T}hailand}.
\newblock \bibinfo{journal}{Kasetsart Journal (Natural Science)}
  \bibinfo{volume}{39}, \bibinfo{pages}{8--15}.
\bibitem[{Tchobanoglous et~al.(2014)Tchobanoglous, Stensel, Tsuchihashi,
  Burton, Abu-Orf, Bowden and Pfrang}]{MetcalfEddy2014}
\bibinfo{author}{Tchobanoglous, G.}, \bibinfo{author}{Stensel, H.D.},
  \bibinfo{author}{Tsuchihashi, R.}, \bibinfo{author}{Burton, F.L.},
  \bibinfo{author}{Abu-Orf, M.}, \bibinfo{author}{Bowden, G.},
  \bibinfo{author}{Pfrang, W.}, \bibinfo{year}{2014}.
\newblock \bibinfo{title}{Wastewater Engineering: Treatment and Resource
  Recovery}.
\newblock \bibinfo{edition}{5} ed., \bibinfo{publisher}{McGraw-Hill Education},
  \bibinfo{address}{New York}.
\bibitem[{Tedeschi(2019)}]{Tedeschi2019}
\bibinfo{author}{Tedeschi, L.O.}, \bibinfo{year}{2019}.
\newblock \bibinfo{title}{Asn-asas symposium: Future of data analytics in
  nutrition: Mathematical modeling in ruminant nutrition: approaches and
  paradigms, extant models, and thoughts for upcoming predictive analytics1,2}.
\newblock \bibinfo{journal}{Journal of Animal Science} \bibinfo{volume}{97},
  \bibinfo{pages}{1921--1944}.
\newblock \DOIprefix\doi{10.1093/jas/skz092}.
\bibitem[{Tedeschi et~al.(2021)Tedeschi, Greenwood and Halachmi}]{Tedeschi2021}
\bibinfo{author}{Tedeschi, L.O.}, \bibinfo{author}{Greenwood, P.L.},
  \bibinfo{author}{Halachmi, I.}, \bibinfo{year}{2021}.
\newblock \bibinfo{title}{Advancements in sensor technology and decision
  support intelligent tools to assist smart livestock farming}.
\newblock \bibinfo{journal}{Journal of Animal Science} \bibinfo{volume}{99},
  \bibinfo{pages}{skab038}.
\newblock \DOIprefix\doi{10.1093/jas/skab038}.
\bibitem[{{The European Commission}(2019)}]{GreenDeal2019}
\bibinfo{author}{{The European Commission}}, \bibinfo{year}{2019}.
\newblock \bibinfo{title}{{The European Green Deal}}.
\newblock \bibinfo{howpublished}{\url{https://commission.europa.eu}}.
\newblock \bibinfo{note}{Accessed: 2025-11-18}.
\bibitem[{Thomassen et~al.(2008)Thomassen, Dalgaard, Heijungs and
  de~Boer}]{Thomassen2008}
\bibinfo{author}{Thomassen, M.A.}, \bibinfo{author}{Dalgaard, R.},
  \bibinfo{author}{Heijungs, R.}, \bibinfo{author}{de~Boer, I.},
  \bibinfo{year}{2008}.
\newblock \bibinfo{title}{Attributional and consequential lca of milk
  production}.
\newblock \bibinfo{journal}{The International Journal of Life Cycle Assessment}
  \bibinfo{volume}{13}, \bibinfo{pages}{339--349}.
\newblock \DOIprefix\doi{10.1007/s11367-008-0007-y}.
\bibitem[{Whittemore and Fawcett(1974)}]{WhittemoreFawcett1974}
\bibinfo{author}{Whittemore, C.T.}, \bibinfo{author}{Fawcett, R.H.},
  \bibinfo{year}{1974}.
\newblock \bibinfo{title}{Model responses of the growing pig to the dietary
  intake of energy and protein}.
\newblock \bibinfo{journal}{Animal Science} \bibinfo{volume}{19},
  \bibinfo{pages}{221–231}.
\newblock \DOIprefix\doi{10.1017/S0003356100022789}.
\bibitem[{Zhang et~al.(2014)Zhang, Liu, Wang and Li}]{Zhang2014}
\bibinfo{author}{Zhang, G.F.}, \bibinfo{author}{Liu, D.W.},
  \bibinfo{author}{Wang, F.L.}, \bibinfo{author}{Li, D.F.},
  \bibinfo{year}{2014}.
\newblock \bibinfo{title}{Estimation of the net energy requirements for
  maintenance in growing and finishing pigs1,2}.
\newblock \bibinfo{journal}{Journal of Animal Science} \bibinfo{volume}{92},
  \bibinfo{pages}{2987--2995}.
\newblock \DOIprefix\doi{10.2527/jas.2013-7002}.

\end{thebibliography}
}
\end{document}